\documentclass[11pt,reqno,twoside]{amsart}
\usepackage{amssymb,amsmath,amsthm,amsfonts,mathrsfs,soul,color,paralist}
\usepackage[utf8]{inputenc}
\usepackage{enumerate}
\usepackage{hyperref}
\usepackage{esint}
\usepackage{xcolor}
\usepackage{array}
\usepackage{appendix}
\usepackage[normalem]{ulem}
\usepackage{bm}

\newtheorem{theorem}{Theorem}[section]
\newtheorem{corollary}[theorem]{Corollary}
\newtheorem{lemma}[theorem]{Lemma}
\newtheorem{proposition}[theorem]{Proposition}

\newtheorem{definition}[theorem]{Definition}
\newtheorem{remark}[theorem]{Remark}

\newcommand{\R}{\mathbb R}
\newcommand{\N}{\mathbb N}
\renewcommand{\d}{\mathrm d}

 \newcommand{\dis}{\displaystyle}

\newcommand{\beq}{\begin{equation}}
\newcommand{\eeq}{\end{equation}}

\title[]{A unified analysis of front propagation in reaction-diffusion-convection equations with generalized diffusion operators }
\author[Anceschi F.]{Francesca Anceschi}
\address[Anceschi]{Universit\`a degli Studi dell'Insubria, Dipartimento di Scienza e Alta Tecnologia, Via Valleggio 11, 22100 Como, Italy}
\email{francesca.anceschi@uninsubria.it}

\author[Marcelli C.]{Cristina Marcelli}
\address[Marcelli]{Universit\`a Politecnica delle Marche, Dipartimento di Ingegneria Industriale e Scienze Matematiche, Via Brecce Bianche 12, 60131 Ancona, Italy}
\email{c.marcelli@staff.univpm.it}

\author[Papalini F.]{Francesca Papalini}
\address[Papalini]{Universit\`a Politecnica delle Marche, Dipartimento di Ingegneria Industriale e Scienze Matematiche,
Via Brecce Bianche 12, 60131 Ancona, Italy}
\email{f.papalini@staff.univpm.it}

\subjclass[2020]{Primary: 35C07, 35K57; secondary: 34B16, 35K65, 35K55}
\keywords{Reaction-diffusion equations, travelling waves, nonlinear diffusion, saturating diffusion, relativistic diffusion.}

\begin{document}

\begin{abstract}
We investigate the existence and qualitative properties of traveling wavefronts for a broad class of reaction-diffusion-convection equations 
  of the type 
\[ f(u) u_x + g(u) u_t = \left( \Phi ( \left[ D(u)\right]_x) \right)_x + \rho(u) , \qquad (x,t) \in \mathbb{R} \times [0, + \infty),\] 
 where $f$ is an advection term, $g$ is an accumulation term, $D$ stands for the diffusivity and $\rho$ is a monostable-type reaction term. Finally, $\Phi$ is a quite general operator defined in an interval $I$ containing 0 in its interior, with $\Phi(0)=0$ and $\Phi$ strictly increasing in a neighborhood of 0.  We underline that this formulation covers the classical case where $\Phi$   is a homeomorphism on $\R$, the saturating diffusion case, the relativistic case and lastly non monotone diffusion such as the Perona-Malik operator.
 
 We present a general existence and uniqueness result for t.w.s., showing the existence of a threshold speed $c^*$ for the admissible wave speed. Moreover, we provide lower and upper bounds for $c^*$ and discuss the admissibility of the critical speed $c^*$.
\end{abstract}

\maketitle

\section{Introduction}

The focus of the paper is the analysis of the existence and the properties of traveling wave solutions to the following general advection-reaction-diffusion equation 
\beq \label{eq:eq1} f(u) u_x + g(u) u_t = \left( \Phi ( \left[ D(u)\right]_x) \right)_x + \rho(u) , \qquad (x,t) \in \mathbb{R} \times [0, + \infty),\eeq
where the functions $f,g,\rho$  describe convection, accumulation and reaction, respectively. Here we consider monostable equations, that is with $\rho>0$ in $(0,1)$. The term $D$ stands for the diffusion potential and finally $\Phi$ describes the constitutive law governing the diffusive flux. 
Depending on the choice of $\Phi$, equation \eqref{eq:eq1} captures different diffusion mechanisms, leading to models with distinct mathematical and physical properties. We underline that this framework includes models with  state-dependent accumulation coefficients.

The study of traveling wave solutions (t.w.s.) is  of particular significance in the framework  of advection-reaction-diffusion equations, due to  their role in the context of  asymptotic behaviour of the solutions of the PDE (see, e.g., the recent paper \cite{Guo}). 
This has prompted a large number of studies on the existence and properties of the t.w.s, for various types of reaction-diffusion equations, dealing with non linear diffusion coefficient which can degenerate at one or both the equilibria, or changing-sign diffusivities (see, e.g. \cite{BCM} for changing-sign diffusivities, \cite{6} and \cite{M2} for equations involving a state-dependent accumulation term).

\smallskip
Motivated by some models, many authors have considered various types of nonlinear differential operator $\Phi$, such as the classical $p-$Laplacian operator or the $(p,q)$-Laplacian, which  is not a homogeneous operator when $p \ne q$, and 
hence prevents a straightforward application of almost any usual argument
requiring additional care. 
These types of operators arise quite naturally when taking into account an increased number of terms
in the Taylor expansion of a quasi-linear operator, and find their application in describing chemical reactions and 
some physical phenomena (see \cite{S3, S5, S13}). 

Furthermore, in the recent work \cite{A} reaction diffusion equations driven by a general continuous increasing monotone 
operator $\Phi$, a class to which the $(p,q)$-Laplacian belongs, were considered, involving also a nonlinear accumulation coefficient $g$.

\medskip
Beyond the setting with strictly increasing homeomorphisms $\Phi:\R\to \R$, 
several physically relevant phenomena require  different diffusion mechanisms. Among these, saturating diffusion models are characterized by a bounded diffusive flux, which can be described by non-surjective functions $\Phi$ with bounded range. For instance, in \cite{CMS1} and \cite{CMS2} reaction-diffusion equations driven  by a Perona-Malik type operator $\Phi(s)=\frac{s}{s^2+1}$, have been investigated, while in \cite{GS} the study of t.w.s. was carried out for $\Phi(s)=\frac{s}{\sqrt{s^2+1}}$.
A further relevant contribution is \cite{CCC}, where flux-limited reaction-diffusion equations of porous-medium type are investigated, including the occurrence of discontinuous traveling waves. The corresponding flux depends explicitly on the state variable, so that the model does not generally fall within the constitutive framework considered here.

 Another important class is represented by relativistic-type diffusion models, where the constitutive law $\Phi$ is defined only  for bounded gradients, like   in the electrostatic formulation of Born–Infeld electrodynamics, where $\Phi(s)=\frac{s}{{\sqrt{1-s^2}}}$ (see \cite{BI}).
In the very recent paper  \cite{DGZ}, a general relativistic-type operator was considered and the existence of t.w.s. has been investigated.

\medskip
A broad class of reaction-diffusion equations with general divergence-form fluxes  was investigated by Arias and Campos in \cite{AC}. They consider the equation
\[ u_t = (a(u,u_x))_x + f(u)\]
where $a$ is  a very general continuous function, odd with respect to the second argument, 
  and provide a detailed characterization of admissible wave speeds for different notions of traveling wave solutions.
However, their model does not include nonlinear convection or a state-dependent accumulation coefficient, and no general explicit estimates for the critical wave speed are provided. 

\medskip
The aim of the present paper is to establish a unified existence theory for traveling wave fronts in reaction-diffusion-convection equations of the type \eqref{eq:eq1},  including a broad class of nonlinear diffusion operators. Our framework simultaneously allows for state-dependent accumulation, nonlinear convection, and possibly degenerate diffusion, while encompassing diffusion laws with unbounded flux, saturating diffusion laws, and relativistic-type diffusion laws as well as  non monotone operators, such as the Perona-Malik one.

\smallskip
More precisely, we consider  a continuous operator $\Phi:I\to \R$, where $I\subseteq \R$ is a given interval containing  0 in its interior, such that 

\smallskip

(A1) $\Phi$ is strictly increasing in a neighborhood of zero  and
		\beq 
		|\Phi(-s)|\sim \lambda_0 s^q \ \ \text{ as } s \to 0^+, \quad \text{ for some constants }\  \lambda_0, q >0.
		\label{ip:beta-intro}\eeq

In \eqref{ip:beta-intro} we only consider the behavior of $\Phi$ in a left neighborhood of 0, since, as we will clarify later, we will search for decreasing fronts. Note that \eqref{ip:beta-intro} implies that $\Phi(0)=0$.
Moreover, we underline that we do not impose any symmetry assumption on the constitutive function $\Phi$, thereby allowing the diffusive response to depend on the sign of the spatial gradient.

Throughout the paper we denote by $I_0\subseteq I$ the largest interval containing 0 where $\Phi$ is strictly increasing. For instance, when $\Phi$ is  the Perona-Malik operator we have $I_0=[-1,1]$.

\smallskip
As regards the coefficient of equation \eqref{eq:eq1} we require only minimal conditions, indeed we assume the following set of assumptions:

\medskip
\begin{itemize}
	\item[(A2)] $f,g \in  C([0,1])$, with  
	$ g(0)>0 $;
	
	\item[(A3)] $\rho \in C([0, 1]) $, $\rho(0)=\rho(1)=0$ and $\rho(\xi) >0$ in $(0,1)$;

	\item[(A4)] $D:(0,1) \to \mathbb{R}$ is a $C^1$ function, such that put $d(\xi):=\frac{\d}{\d \xi} D(\xi)$ we have
		\[
			 d(\xi)>0 \qquad \text{for every } \xi \in (0,1).
		\]

\end{itemize}
Note that we ask for $d$ to be strictly positive just in the open interval $(0,1)$, so that $d$ can vanish at the extrema 0 and 1. So, our framework  covers  situations of possible degenerate or doubly degenerate diffusion.

\smallskip
Along the paper we will also assume that 
\beq \label{ip:prodotto} \rho(\xi)d(\xi)\to 0 \ \text{ as } \xi\to 0 \quad \text{ and } \quad  \rho d\in L^1(0,1);
\eeq
\beq \label{ip:h01-intro} \text{there exist }
\	k_0 := \lim \limits_{\xi \to 0^+} \frac{(\rho(\xi)d(\xi))^q}{\xi}\in [0,+\infty]\eeq
where $q$ is the same exponent appearing in assumption \eqref{ip:beta-intro}.

\bigskip

Within this setting, we establish necessary and sufficient conditions for the existence of traveling wave fronts, characterize the admissible wave speeds through a critical threshold $c^*$ and derive explicit lower and upper estimates for the critical speed $c^*$. Finally, we address the admissibility of the critical speed, that is the existence of a t.w.s. having speed $c^*$, which is a delicate question in the case of saturating diffusion due to the possible influence of the advection term $f$.

\medskip
Let us now clarify the definition we adopt for  t.w.s. Recall that a t.w.s is a solution $u$ of \eqref{eq:eq1} such that $u(x,t)=v(x-ct)$ for some one-variable function $v$ and wave speed $c$. So, differentiating with respect the wave variable $z:=x-ct$,  \eqref{eq:eq1} becomes 
\[ \left( \Phi( \left[ D(v ) \right] ') \right)' + \left( c g(v) - f(v) \right) v'+ \rho(v) = 0.\]
Moreover, when searching for right t.w.s the natural boundary conditions are $v(-\infty)=1$ and $v(+\infty)=0$. Nevertheless, the possible degeneracy of the diffusion may lead to a loss of regularity at the extrema, making it necessary to consider the following more general notion of solution.

\begin{definition} \label{def:def2}
	A t.w.s. to \eqref{eq:eq1} is a function $v \in C^1(a,b)$, with $(a,b) \subseteq \mathbb{R}$,
	such that $0 < v(z) < 1$ for every $z \in (a,b)$, $\Phi \circ [D(v)]' \in C^1(a,b)$, satisfying
	\begin{align} \label{eq:c1}
		&\left( \Phi( \left[ D(v ) \right] ') \right)' + \left( c g(v) - f(v) \right) v'+ \rho(v) = 0,
		\qquad \text{in } (a,b)  \\ \label{eq:c2}
		&v(a^+) = \lim \limits_{z \to a^+} v(z) = 1, 
		\qquad v(b^-) = \lim \limits_{z \to b^-} v(z) =0, \\ \label{eq:c3}
		&\lim \limits_{z \to b^-} \Phi( \left[ D(v (z)) \right] ') = \lim \limits_{z \to a^+} \Phi( \left[ D(v(z) ) \right] ')  = 0. 
	\end{align}
	From now on, we will denote by $J_v := (a,b)$.
\end{definition}

\medskip

In this paper we limit the study to the t.w.s. $v$ such that $[D(v(z))]'\in I_0$ for all $z\in J_v$. Of course, this is an effective limitation only if the operator is not globally strictly monotone (like in the case of Perona-Malik operator) and when dealing with necessary conditions for the existence of t.w.s.

So, from now on we add the following condition to the definition of t.w.s.:

\beq\label{ip:domin}
[D(v(z))]' \in I_0 \quad \text{ for every } z \in J_v.
\eeq

We do not analyze here the possible occurrence of t.w.s. such that $[D(v(z))]'\not \in I_0$. However, we mention that  \cite{CMS1} it was proved that  in the case of Perona-Malik operator there are no such t.w.s. 

\bigskip
Our first result concerns a necessary condition for the existence of t.w.s. and the uniqueness of the wave profile.

\medskip

\begin{theorem} \label{t:nec_intro}
Assume \eqref{ip:beta-intro}-\eqref{ip:h01-intro}.
If \eqref{eq:eq1} admits t.w.s. for some $c$, then $k_0<+\infty$ and 

\beq \label{eq:stimasotto-intro}
	c\ge \frac{1}{g(0)}\left( f(0)+\frac{q+1}{q}\left(q k_0\lambda_0\right)^\frac{1}{q+1}\right).
\eeq

Moreover, the t.w.s. is unique, up to shifts.
\end{theorem}

\medskip
As for the existence of t.w.s., we prove the following  general result concerning the existence for $c$ large enough.

\begin{theorem} \label{t:main-pde} Assume \eqref{ip:beta-intro}- \eqref{ip:h01-intro} with $k_0<+\infty$.
Suppose $g(\xi)>0$ for every $\xi\in[0,1]$ and $\rho d\in L^\infty(0,1)$.

 Then, there exists $c^*\in \R$ such that \eqref{eq:eq1} admits  t.w.s.  if  $c> c^*$,  and does not admit t.w.s if $c<c^*$. 
 
 Moreover, put
 \beq \label{def:omega} \omega_\ell:=\sup_{\xi\in (0,1)} \frac{d(\xi)\rho(\xi)}{|\Phi^{-1}(-\ell\xi)|}, \quad \text{ for } 0<\ell < |\inf \Phi(I_0)|\eeq
  we have
\beq \label{eq:primastimaintro} 
\min_{\xi \in [0,1]} \{c^* g(\xi) - f(\xi)\} \le  \inf_{\ell \in (0,|\inf \Phi(I_0)|)}  (\ell+\omega_\ell).
 \eeq

\end{theorem}

\medskip

Moreover, we show that \medskip
 in the case when $\Phi$ is a strictly increasing homeomorphism on $\R$, the conclusion of Theorem \ref{t:main-pde} holds true even  if $\rho d$ is not bounded  and assuming just $\dis\int_0^\xi g(s)  \d s>0$ for every $\xi\in (0,1)$ (instead of $\min g>0$), provided that for some $C>0$ we have
 $|\Phi(-s)|\le C s^q$ for every $s>0$ (see Theorem \ref{t:infinite}).
This observation shows that the existence of t.w.s. does not necessarily require the accumulation coefficient to be positive everywhere. Indeed, the positivity of its integral averages may suffice, in the case of globally invertible diffusion operators, even when the coefficient changes sign.

\medskip

In regards to the upper bound \eqref{eq:primastimaintro}, note that in many cases the infimum is easily computable. However, in Corollary \ref{cor:main} we also give a more explicit upper bound for the critical speed $c^*$. 

In order to illustrate our results, we list now 
 the following estimates for $c^*$ in some relevant non-classical cases, valid when $g\equiv 1$ and $\rho d \in L^\infty(0,1)$:

\begin{itemize}
\item \ {\em mean curvature operator} \ $\Phi(s):=\dfrac{s}{\sqrt{1+s^2}}$ (generating a saturating diffusion). In this case we have $q=1$, so by \eqref{ip:h01-intro} we have \ 
\beq\label{eq:S0}
S_0:=\dis\sup_{\xi>0} \frac{\rho(\xi)d(\xi)}{\xi}<+\infty.\eeq We obtain
\[ c^*\le  \max f +S_0+1\] and if $S_0\le 1$ we also have 
\[c^*\le  \max f +2\sqrt{S_0}.\]

\item \ {\em relativistic operator} \ $\Phi(s):=\dfrac{s}{\sqrt{1-s^2}}$. Also in this case we have $q=1$, so considered the value $S_0$ above defined, we prove that 
\[ c^*\le  \max f+ \sqrt 2S_0+1.\]

\item \ {\em Perona-Malik operator}  \ $\Phi(s):=\dfrac{s}{1+s^2}$ (generating a non-monotone diffusion flux). Again we have $q=1$ and we obtain (see \eqref{eq:S0})
\[ c^*\le  \max f + 2S_0+\frac12 \] and if $S_0\le \frac14$ we also have 
\[c^*\le  \max f +2\sqrt{S_0}.\]

\end{itemize}

\medskip
Finally, we address the question about the admissibility of the threshold speed $c^*$, that is if \eqref{eq:eq1} admits t.w.s. with speed $c^*$.  This is a relevant question since, as it was proved in some simple models, the solution of the initial value problem for the PDE approaches the t.w.s. having speed $c^*$ for large times (see, e.g. \cite{MR}).

\smallskip
We show that  $c^*$ is admissible  (see Corollary \ref{th:cstar_tws1}), except in the saturating case, for which 
 the question is more delicate since the presence of the advection term $f$ can influence the existence of t.w.s. having speed $c^*$. We provide some sufficient conditions in Corollary  \ref{cor:2}, ensuring the admissibility of $c^*$ also in the saturating case.

\bigskip

We do not investigate here the classification of traveling wave solutions according to whether they reach one or both equilibrium states at finite points. This issue will be addressed in a forthcoming paper.

\bigskip
The paper is organized as follows: Section \ref{sec:sec2CU} concerns the reduction to a singular boundary value problem, which will be investigated in Section \ref{sec:ode}.  Section \ref{sec:mainPDE} contains the main results and finally in Section \ref{sec:ex} we present applications to some relevant cases.

\section{Reduction to a first order singular boundary value problem}
\label{sec:sec2CU}

\medskip

In this section we show that equation \eqref{eq:eq1} may support only 
monotone t.w.s. and show how this property allows us to reduce the study of the existence/non existence of t.w.s. to the solvability of a singular first order boundary value problem.

\medskip

First, we show that assumption \eqref{eq:c3} is not restrictive, because when 
$(a,b) = \mathbb{R}$ it is automatically satisfied.
\begin{proposition}
	\label{prop:limiti}
	Let $v$ be a solution to \eqref{eq:c1} for some $c \in \mathbb{R}$ satisfying \eqref{eq:c2} and \eqref{ip:domin}. Suppose that $d\in L^1(0,1)$. 
	
	Then,
	if $a=-\infty$, we have $\lim \limits_{z \to - \infty} \Phi([D(v(z))]')=0$; 
	if $b=+\infty$, we have $\lim \limits_{z \to + \infty} \Phi([D(v(z))]')=0$.
\end{proposition}
\begin{proof}
	We assume $b=+\infty$, the other case follows analogously. 
	Now, integrating \eqref{eq:c1} in $[z_0,z]$ for some fixed $z_0 \in (a,b)$, we get
	\begin{align*}
		\Phi([D(v(z))]') &= \Phi([D(v(z_0))]') - \int_{v(z_0)}^{v(z)} (cg(s)- f(s)) \, \d s - \int_{z_0}^z \rho(v(s))\, \d s.
	\end{align*}
	Hence, there  exists the limit 
	\begin{equation*}
		\lambda := \lim \limits_{z \to + \infty} \Phi \left( [D(v(z))]' \right) \in [-\infty, \infty).
	\end{equation*}
If $\lambda>0$, then $d(v(z))v'(z)>0$ for $z$ large enough, a contradiction since $d$ is positive and $v(z)\to 0$ as $z\to +\infty$. So, necessarily $\lambda\le 0$. Moreover, if $\lambda<0$, then if $\mu $ is chosen in such a way that $\lambda <\mu<0$, we have $d(v(z))v'(z)< \Phi^{-1}(\mu)<0$ for $z$ large enough. So, integrating in $[z_0,z]$ with $z_0$ large enough we have 
\[-\int_{v(z)}^{v(z_0)} d(s) \d s =\int_{z_0}^z d(v(\tau))v'(\tau)\d \tau< \Phi^{-1}(\mu)(z-z_0),\] and 
 taking the limit as $z\to +\infty$ we get $\dis\int_0^{v(z_0)} d(s) \d s=+\infty$, in contradiction with the assumption $d\in L^1(0,1)$.
\end{proof}

\smallskip

\begin{proposition}
	\label{prop:prop3}
	Let $v$ be a t.w.s. of \eqref{eq:c1}.
	Then $v$ is 
	strictly decreasing in $J_v$, with $v'(z) < 0$ for every $ z \in J_v $.
\end{proposition}

\begin{proof}
Firstly, we show that $v'(z) \ne 0$ for every $z \in J_v$. 
By contradiction, we assume there exists $z_0 \in J_v$ such that 
$v'(z_0)=0$. Then 
\begin{align*}
	\left( \Phi([D(v(z))]') \right)' |_{z=z_0} = \left( \Phi [d(v(z))  v'(z)] \right)' |_{z=z_0}  = - \rho(v(z_0)) < 0,
\end{align*}
because $\rho$ is positive in $(0,1)$ by (A3). Hence, the function 
$\Phi \circ (D \circ v)'$ is strictly decreasing in a neighborhood of $z_0$ and it vanishes at $z_0$.
Thus, $\Phi \circ (D\circ v)'$ is negative in a right neighbourhood of $z_0$, and it is positive in a left one.
Hence, recalling that $\Phi$ is strictly increasing in $I_0$ with $\Phi(0)=0$ and $d$ is positive, the same holds true for $v'$ too. So, put 
\begin{align*}
	z^*= \inf \{ z: \, \, \, v'(\zeta) > 0 \, \, \text{for every } \zeta \in (z, z_0) \}. 
\end{align*}	
by \eqref{eq:c2} we get $z^* > a$, and hence by the minimality property of $z^*$ and the continuity of $v'$ we infer $v'(z^*)=0$. 
Furthermore, it is also true that $v(z^*)=0$. 
This can be proved via contradiction. Indeed, if $v(z^*)>0$ we could repeat 
the same argument just made for $z_0$ and find a right neighborhood where the derivative is
negative, and this is a contradiction given the definition of $z^*$. 

Hence, $v(z^*)=v'(z^*)=0$. Also, note that $v'(\zeta) > 0$ for any $\zeta \in (z^*, z_0)$.
Now,  integrating \eqref{eq:c1} in $[z^*, b)$, since $v(b^-)=0$, by  \eqref{eq:c3} we
 infer
\begin{align*}
	0&= \int_{z^*}^{b}\left( \Phi \left( [ D(v(z))]' \right) \right)' \, \d z + \int_{z^*}^{b} \left( c g(v(z)) - f(v(z)) \right) v'(z) \, \d z
	+ \int_{z^*}^{b} \rho(v(z)) \, \d z\\
	&=  \int_{v(z^*)}^{v(b^-)} \left( c g(\xi) - f(\xi) \right) \d \xi
	+ \int_{z^*}^{b} \rho(v(z)) \, \d z =  \int_{z^*}^{b} \rho(v(z)) \, \d z >0
\end{align*}
This implies that $v'(z) \ne 0$ for every $z \in J_v$.
As a consequence, $v'(z) <0$ for every $z \in J_v$ because of the boundary data. 
\end{proof}

\medskip

The monotonicity property of the t.w.s. allows us to introduce an equivalent singular first order boundary value problem.
\medskip

\begin{proposition} \label{prop:prop8}
	Equation \eqref{eq:eq1} admits t.w.s. with speed $c$ 
	if and only if there exists a solution to the following first order problem
	\begin{equation} \label{eq:pbm1}
	\begin{cases}
		&\dot{y}(\xi) =  \left( c g(\xi) - f(\xi) \right)  + \frac{\rho(\xi ) d(\xi) }{\Phi^{-1}(- y(\xi))} , \qquad \xi \in (0,1), \\
		&y(\xi) > 0 \, \text{ in } (0,1), \quad  y(0^+)=0, \, y(1^-)=0 \, .
	\end{cases}
	\end{equation}
	where $\Phi^{-1}$ denotes the inverse of $\Phi$ in the interval $I_0$.
	
	More precisely, if $v \in C^1(J_v)$ is a t.w.s to \eqref{eq:eq1}, then the function 
	\[ y(\xi) := - \Phi (d(\xi) v'(v^{-1}(\xi))), \quad \xi\in (0,1) \]
			 is $C^1$ and solves \eqref{eq:pbm1}. 
	Vice versa, if $y \in C^1(0,1)$ is a solution to \eqref{eq:pbm1}, then the (unique) solution of    
			\begin{align} \label{eq:aux}
				\begin{cases}
				v' =  \dfrac{\Phi^{-1}(- y(v))}{d(v)}  \\
				v(0)=\dfrac{1}{2}
				\end{cases}
			\end{align}
	defined in its maximal existence interval $J_v= (a,b)$ (possibly unbounded)
			is a t.w.s. for \eqref{eq:eq1}.
\end{proposition}
\begin{proof}
	Let $v \in C^1(J_v)$ be a t.w.s. to \eqref{eq:eq1}.
	Since $v$ is strictly decreasing in $J_v$, with $v' <0$ in $J_v$, then there exists the
	inverse function $v^{-1}:(0,1) \to J_v$ and $v^{-1} \in C^1(0,1)$. 
	Now, we define 
	\begin{align*}
		\psi_v(z) &:= \Phi \left( [D(v(z))]' \right), \qquad z \in J_v,\\
		y(\xi)&:=  - \psi_v( v^{-1}(\xi))=- \Phi (d(\xi) v'(v^{-1}(\xi))), \qquad \xi \in (0,1).
	\end{align*}
	Since $\psi_v \in C^1(J_v)$, we deduce that $y \in C^1(0,1)$ too. Furthermore, 
	\begin{align*}
		\psi_v' (z) =  -  \left( c g(v(z)) - f(v(z)) \right) v' (z) - \rho(v(z) ).
	\end{align*}	
	So, since
	\[
		v'(z) =  \frac{\Phi^{-1} \left( \psi_v (z) \right)}{d(v(z))} =  \frac{\Phi^{-1}(- y(v(z)))}{d(v(z))}, 
	\]
	 for every $\xi \in (0,1)$ we have 
	\[
		\dot{y}(\xi) = - \frac{\psi_v' (v^{-1}(\xi))}{v'(v^{-1}(\xi))} = \left( c g(\xi) - f(\xi) \right)  + \frac{\rho(\xi ) d(\xi) }{\Phi^{-1}(- y(\xi))}.
	\]
	Finally, by \eqref{eq:c3}, we have $\lim \limits_{\xi \to 0^+} y(\xi) =-\lim \limits_{z \to b^-} \psi_v(z) = 0$
	and $\lim \limits_{\xi \to 1^-} y(\xi) =-\lim \limits_{z \to a^+} \psi_v(z) = 0$. 
	
	Now, on the contrary let us assume problem \eqref{eq:pbm1} admits a solution $y \in C^1(0,1)$.
	Then, we consider the solution $v$ to problem \eqref{eq:aux} in its maximal interval of existence $J_v=(a,b)$. 
	Of course, $v \in C^1(J_v)$ and $y(v) = - \Phi \left( v' d(v)  \right)$ for every $z \in J_v$. So, 
	\begin{align*}
		- \left( \Phi \left( v'(z) d(v(z))  \right) \right)' 
		&=  \dot{y}(v(z)) v'(z)\\
		&=  \left( c g(v(z)) - f(v(z)) \right) v'(z)  + \frac{\rho(v(z)) d(v) v'(z) }{\Phi^{-1}( \Phi \left( v'(z) d(v(z))  \right))} \\
		&=  \left( c g(v(z)) - f(v(z)) \right) v'(z) + \rho(v(z)).
	\end{align*}
	Moreover, since $v$ is strictly decreasing, there exists $v(a^+)= \lim  \limits_{z \to a^+} v(z) \leq 1$. 
	If $v(a^+)<1$, then necessarily $a = - \infty$, otherwise $J_v$ is not the maximal existence interval and 
	\[
		0 < y(v(a^+)) = \lim \limits_{z \to - \infty} y(v(z)) = \lim \limits_{z \to - \infty}  - \Phi \left( [D(v(z))]'  \right).
	\]
 So, there exists
\[ \lim_{z\to -\infty} v'(z)= \frac{\Phi^{-1}(-y(v(a^+)))}{d(v(a^+))} <0\]
in contradiction with the boundedness of $v$.
	Similarly, we obtain 
	 $v(b^-)=0$. 
	
	Finally,  
	\[
		\lim \limits_{\xi \to 1^-} y(\xi) = \lim \limits_{z \to a^+}  - \Phi \left( v'(z) d(v(z))  \right)= \lim \limits_{\xi \to 0^+} y(\xi) 
		= \lim \limits_{z \to b^-} - \Phi \left( v'(z) d(v(z))  \right)  = 0.
	\]
\end{proof}

We conclude the section with the following remark, concerning the sign of the admissible wave speeds.

\begin{remark} \label{rem:rem1} \rm
	If a t.w.s. exists, then $ c \dis\int_0^1 g(s) \, ds > \int_0^1 f(s) \, ds$. Indeed, if we integrate 
	\eqref{eq:c1} in $(a,b)$, we get
	\begin{align*}
		\int_a^b\left( \Phi( \left[ D(v(z) ) \right] ') \right)'  \, \d z &+ \int_a^b \left( c g(v(z)) - f(v(z)) \right) v'(z) \, \d z + \int_a^b \rho(v(z))  \, \d z = 0.
	\end{align*}
	Then, from \eqref{eq:c3}, it follows that the first term on the lefthand side is null, and
	by also enforcing (A2) we get 
	\begin{align*}
		0 <  \int_a^b \rho(v(z)) \, \d z 
		= \int_0^1 \left( c g(s) - f(s) \right) \, \d s ,
	\end{align*}
	implying that $\dis c \int_0^1 g(s) \, \d s > \int_0^1 f(s) \, \d s$. In particular, when $f \equiv 0$ then $ \dis c \int_0^1 g(s) \, \d s > 0$. So, if moreover  $\dis\min_{\xi\in[0,1]} g(\xi) \ge 0$,  then 
$c>0$. 
\end{remark}

\section{Study of the first order boundary value problem}
\label{sec:ode}

\medskip

In light of Proposition \ref{prop:prop8}, the existence of t.w.s. can be reduced to the solvability of the singular boundary value problem \eqref{eq:pbm1}. To this purpose, in this section we investigate the properties of the positive solutions of the equation

\begin{equation}
	\label{eq:ode}
	\dot{y}(\xi) = c g(\xi) - f(\xi) - \frac{h(\xi)}{\Psi(y(\xi))}, \qquad \xi \in (0,1),
\end{equation}
and the solvability of the related b.v.p.

\label{sec:exode}

\begin{equation} \label{eq:pbm1_app}
(P_c): \quad	\begin{cases}
		&\dot{y}(\xi) = c g(\xi ) - f(\xi )  - \dfrac{ h(\xi)}{\Psi(y(\xi))} , \qquad \xi \in (0,1), \\
		&y(\xi) > 0 \,  \text{ in } (0,1), \, \ y(0^+)=0, \, y(1^-)=0 \,  
	\end{cases}
	\end{equation}
	
	\smallskip\noindent
	where:
	
	\begin{itemize}
	\item $f,g$ are continuous functions with $g(0)>0$, 
	\item  $\Psi : [0,\beta) \to \mathbb{R}$ is a continuous strictly increasing 
		function, for some $\beta\le +\infty$, such that $\Psi(0)=0$,
\item		$h \in C([0, 1)) \cap L^1(0,1)$, with $h(\xi)>0$ in $(0,1)$ and $h(0)=0$.
		\end{itemize}
If $\beta < + \infty$ and $\Psi(\beta^-)< + \infty$, from now on we identify $\Psi$ with its continuous extension in the closed interval $[0, \beta]$, thus allowing $\Psi$ to be defined in $\beta$, too.		
		 Moreover, we will assume that there exist positive constants $\kappa, p$ such that 
		\beq  \Psi(\xi)\sim \kappa \xi^p \ \ \text{ as } \xi \to 0^+, \quad \text{ for some constants }\  \kappa,p >0 
		\label{ip:beta}
\eeq	
and
\beq \label{ip:h01} \text{ there exists  }
\	h_0 := \lim \limits_{\xi \to 0^+} \frac{h(\xi)}{\xi^p}\in [0,+\infty].
\eeq

\medskip
\subsection{Properties of the solutions of \eqref{eq:ode}}
First of all, we study the behavior of the solutions to \eqref{eq:ode}  at the endpoints of the interval $(0,1)$. 
 \begin{lemma}
 	\label{lem:extrem} Assume \eqref{ip:beta}, \eqref{ip:h01}.
	Let $y \in C^1(a,b)$ be a positive solution to \eqref{eq:ode}, where $(a,b)\subseteq (0,1)$ is its maximal existence interval.
	
Then:

\begin{itemize}
\item if  $y(a^+)=0$ 
	then $a=0$, $h_0 < + \infty$ and there exists $\dot{y}(0){\color{red}^+}$, which is 
	a zero of the function 
\beq	\eta_0(t) := |t|^{p +1} - (c g(0) - f(0) ) |t|^{p} + \frac{h_0}{\kappa};\label{def:eta0}\eeq

	\item if $b=1$, $y(1^-)=0$, and there exists $
	 \lim \limits_{\xi \to 1^-} \frac{h(\xi)}{(1-\xi)^p}=:h_1$, then there exists 
	$\lim \limits_{\xi \to 1^-} \dfrac{y(\xi)}{1-\xi} \in [0, + \infty]$. Moreover, if $h_1 < + \infty$,
	then there exists $\dot{y}(1){\color{red}^-}$ and it is a zero of the function 
	\beq \eta_1 (t)= |t|^{p +1} + (c g(1) - f(1) ) |t|^{p} - \frac{h_1}{\kappa} \label{def:eta1} .\eeq
    \end{itemize}
 \end{lemma}
 
 \begin{proof}	
Let us prove the assertion concerning the extremum $a$.
  By contradiction, assume $y(a^+)=0$ with $a > 0$. 
    Then $
        \Psi(y(a^+))=0$ and  $ h(a)>0$. So,
   
	\[	 \lim \limits_{\xi \to a^+}  \dot{y}(\xi) \Psi(y(\xi)) 
		 = \lim \limits_{\xi \to a^+} \left( \left( c g(\xi) - f(\xi) \right) \Psi(y(\xi)) - h(\xi) \right) = - h(a) < 0 .\]
Hence,  $\dot y(\xi)\Psi(y(\xi))<0$
	in a right neighbourhood of $a$. Since $y$ is a positive solution, then  $\Psi \circ y >0$ and thus we conclude
	$\dot{y} < 0$ in a right neighbourhood of $a$. 
	This is a contradiction, since $y(a^+) =0$. 

    \medskip
    
	Now, we show that $h_0$ is a finite  limit. In order to do this, choose 
	 	$M > \max \{ | c g(\xi) - f(\xi) | : \, \, \xi \in [0,1] \}.$
	 Then by \eqref{eq:ode} we infer
	 \begin{align*}
	 	\dot{y}(\xi) \leq c g(\xi) - f(\xi) \leq M \qquad \text{for every } \xi \in (0,1).
	 \end{align*}
    Thus, integrating and recalling that $y(0^+)=0$, we get 
	 	$y(\xi) \leq M\xi$, for every $ \xi \in [0,1).$
	 Thus, by \eqref{eq:ode} it follows
	 \begin{align*}
	 	\dot{y}(\xi) \leq  M - \frac{h(\xi)}{\Psi(M\xi)} = M -   \frac{h(\xi)}{\xi^p}  \frac{(M\xi)^p}{\Psi(M\xi)} \frac{1}{M^p} 
		\qquad \text{for every } \xi \in (0,1].
	 \end{align*}
	 Now, taking the limit as $\xi \to 0^+$ and recalling \eqref{ip:beta} and \eqref{ip:h01},  if 
	 $h_0=+\infty$
	 then $\dot{y}(\xi) \to - \infty$ as $\xi \to 0^+$, and this 
	 is a contradiction because $y(0^+)=0$.

\medskip
    
	 Thirdly, we prove that  there exists $\dot{y}(0)$. To do this, we define
	 \begin{align} \label{eq:zeta}
	 	\zeta(\xi) = \frac{ y(\xi)}{\xi}, \, \, L_0:= \limsup \limits_{\xi\to0^+}\zeta(\xi), 
		\, \, \ell_0:= \liminf \limits_{\xi\to0^+} \zeta(\xi),
	 \end{align}
	 and by contradiction assume that $\ell_0 < L_0$. Then, for every $s \in (\ell_0, L_0)$ there exist two decreasing sequences 
	 $\{ \xi_n \}_n$ and $\{v_n \}_n$ converging to $0$ such that 
	 \begin{align*}
	 	\zeta(\xi_n) = \zeta(v_n) = s, \ \ \dot{\zeta}(\xi_n) \geq 0, \ \
		\dot{\zeta}(v_n) \leq 0 \, \, \text{for every } n \in \mathbb{N}.
	 \end{align*}
	 Then,
	 $\dot{\zeta}(\xi) = \frac1\xi \left( \dot{y}(\xi) - \zeta(\xi) \right) $,
	  and thus for every $n \in \mathbb{N}$ we get $s= \zeta(\xi_n) \leq  \dot{y}(\xi_n)$.
	 So, since $y$ is a solution to \eqref{eq:ode} and $\zeta$ is defined as in \eqref{eq:zeta}, we have $y(\xi_n)=s\xi_n $ and 
	 \[ 
	 	s \leq c g(\xi_n) - f(\xi_n) -  \frac{h(\xi_n)}{\xi_n^p} \frac{(s\xi_n)^p}{\Psi(s\xi_n)}\frac{1}{s^p}.\]
	 Then,  taking $n \to + \infty$ and recalling that $y(0^+)=0$, we infer
	 \begin{align*}
	 	 s \leq c g(0) - f(0) - \frac{h_0}{\kappa s^{p} } \qquad \text{for every } s \in (\ell_0, L_0).
	 \end{align*}
Similarly, if we consider $\{ v_n \}_n$ instead of $\{ \xi_n \}_n$, then we get
	  \begin{align*}
	 	 s \geq c g(0) - f(0) - \frac{h_0}{\kappa s^{p} } \qquad \text{for every } s \in (\ell_0, L_0).
	 \end{align*}
	 All in all, this implies that $ s - c g(0) + f(0) +  \dfrac{h_0}{\kappa s^{p} } = 0$ for every $s \in (\ell_0, L_0)$,
	  a contradiction. 
	 Then, $\ell_0 = L_0$ and the limit $ \lim \limits_{\xi\to 0^+} \frac{y(\xi)}{\xi} =:\lambda \geq 0$ exists. 
	
	 Now, since $y$ is a solution to \eqref{eq:ode}, we have 
	\begin{align} \label{eq:9}
	 	\dot{y} (\xi)
		&= 
		c g(\xi) - f(\xi) - \frac{h(\xi)}{\xi^p}  \frac{(y(\xi))^p}{\Psi(y(\xi))}  
		 \frac{\xi^p}{(y(\xi))^p}. 
	 \end{align}
	Since by the first part of this lemma $h_0$ is a finite  limit, then, by 
	 \eqref{ip:h01}, we infer $\lambda < + \infty$,
	Otherwise, if $\lambda=+\infty$, then $\dot{y}(\xi) \to cg(0) - f(0)$ as $\xi \to 0^+$, which is a contradiction since such a limit has to be equal to $\lambda$.

	 On one hand, if $\lambda > 0$, then by \eqref{eq:9} there exists the limit $\dot{y}(0^+)$ too and 
	 its value necessarily coincides with $\lambda$. Therefore, 
	 \begin{align*}
	 	\lambda = c g(0) - f(0) - \frac{h_0}{\kappa \lambda^p}
	 \end{align*}
implying that the function $\eta_0$ defined in \eqref{def:eta0} vanishes at $\lambda=\dot y(0){\color{red}^+} $. 
		 On the other hand, if $\lambda = 0$, then also $h_0=0$, because otherwise $\dot{y}(\xi) \to - \infty$, which is 
	 a contradiction. So, if $\lambda = 0$, it is a zero of  $\eta_0$.
	
\bigskip
	  The local analysis around the point $1$ can be performed similarly by replacing  the function $\zeta$ with the function $\theta$, defined as follows:
	\begin{align} \label{eq:zeta1}
	 	\theta(\xi) = \frac{ y(\xi)}{1-\xi}, \, \, L_1:= \limsup \limits_{\xi\to1^-}\theta(\xi), 
		\, \, \ell_1:= \liminf \limits_{\xi\to1^-} \theta(\xi).
	 \end{align}
	 Once again, by contradiction we assume that $\ell_1 < L_1$. Then, for every $s \in (\ell_1, L_1)$, 
	 there exist two increasing sequences 
	 $\{ \xi_n \}_n$ and $\{v_n \}_n$ converging to $1$ such that 
	 \begin{align*}
	 	\theta(\xi_n) = \theta(v_n) = s, \, \, \dot{\theta}(\xi_n) \geq 0, \, \, 
		\dot{\theta}(v_n) \leq 0 \, \, \, \text{for every } n \in \mathbb{N}.
	 \end{align*}
	 Then, 
	 $\dot{\theta}(\xi) = \frac{1}{1-\xi} \left( \dot{y}(\xi) + \theta(\xi) \right) $,
	  and thus for every $n \in \mathbb{N}$ we get $s= \theta(\xi_n) \geq - \dot{y}(\xi_n)$.
	 So, since $y$ is a solution to \eqref{eq:ode} and $\theta$ is defined as in \eqref{eq:zeta1}, we have 
	 \[
	 	s \geq - c g(\xi_n) + f(\xi_n) + \frac{h(\xi_n)}{(1-\xi_n)^p} \frac{(s(1-\xi))^p}{\Psi(s(1-\xi_n))}\frac{1}{s^p}.
	 \]
	 Then,  by taking $n \to + \infty$ and recalling that $y(1^-)=0$, we obtain that $h_1<+\infty$ and
	 \begin{align*}
	 	 s \ge - c g(1) + f(1) + \frac{h_1}{\kappa s^{p} } \qquad \text{for every } s \in (\ell_1, L_1).
	 \end{align*}
	 Now, if we consider $\{ v_n \}_n$ instead of $\{ \xi_n \}_n$, as before 
	 we get the opposite implication.
	 All in all, $ s + c g(1) - f(1) - \dfrac{h_1}{\kappa s^{p} } = 0$ for every $s \in (\ell_1, L_1)$,
	 which is a contradiction. 
	 Then $\ell_1 = L_1$ and $\Lambda := \dis\lim_{\xi\to 1^-} \frac{y(\xi)}{1-\xi} \geq 0$ exists, finite or not.
	 
	 Now, if we assume $h_1<+\infty$, since $y$ is a solution to \eqref{eq:ode} we have
	\beq \label{eq:91}
	 	\dot{y} (\xi)=
		c g(\xi) - f(\xi) - \frac{h(\xi)}{(1-\xi)^p}  \frac{(y(\xi))^p}{\Psi(y(\xi))}\frac{(1-\xi)^p}{(y(\xi))^p},
	 \eeq
	and thus $\Lambda< + \infty$ since otherwise, 
	$\dot{y}(\xi) \to cg(1) - f(1)$ as $\xi \to 1^-$, which is a contradiction.
	To conclude, we observe that if $\Lambda > 0$, then by \eqref{eq:91} there exists the limit $\dot{y}(1^-)$ 
	too and its value necessarily coincides with $-\Lambda$. So, $\dot y(1){\color{red}^-}=-\Lambda$ is a zero of the function $\eta_1$ defined in \eqref{def:eta1}. 
	 On the other hand, if $\Lambda = 0$, then also $h_1=0$, because otherwise $\dot{y}(\xi) \to - \infty$, 
	 which is a contradiction. Moreover, even when $\Lambda = 0$ it is a zero of the function $\eta_1$.
\end{proof}

\smallskip

\begin{remark}\rm \label{rem:h1} We underline that the proof of the previous lemma does not prove that $h_1<+\infty$. During the proof we state that $h_1<+\infty$ if $\ell_1<L_1$, but this is a contradiction. So, in order to ensure the differentiability of the solution at $1$ we need to assume that $h_1<+\infty$, unlike what happens for the extremum 0.
\end{remark}

In the rest of this subsection we will employ the method of lower and upper solutions. Hence, we recall
their definition, and a technical lemma collecting useful properties for solutions to \eqref{eq:ode}. 
A function $y \in C^1(I)$, with $I \subset (0,1)$, is a lower [upper] solution to \eqref{eq:ode}, if 
\begin{align*}
	\dot{y} \leq \, [\geq] \,  cg(\xi) - f(\xi) - \frac{h(\xi)}{\Psi \left( y (\xi) \right)} \qquad \text{for every } \xi \in I. 
\end{align*}

The following comparison is classical, see for instance \cite[Theorem 9.5 - 9.6]{13}. 
\begin{lemma}
	\label{lem:sottosol}
	Let $y$ be a solution to \eqref{eq:ode} in $I \subset (0,1)$ and let $\xi_0 \in I$ be fixed. Moreover, let $\varphi$ be 
	a lower solution to \eqref{eq:ode}. Then, 
	\begin{itemize}
		\item if $y(\xi_0) \geq \varphi(\xi_0)$, then $y(\xi) \geq \varphi(\xi)$ for every $\xi \geq \xi_0$;
		\item if $y(\xi_0) \leq \varphi(\xi_0)$, then $y(\xi) \leq \varphi(\xi)$ for every $\xi \leq \xi_0$.
	\end{itemize}
\end{lemma} 

\medskip
\begin{remark}\label{rem:sottosol} \rm As an immediate consequence of Lemmas \ref{lem:extrem} and \ref{lem:sottosol}, we deduce that if there exists a lower-solution $\varphi$ to \eqref{eq:ode}, defined in $(0,1)$, with $\varphi(0^+)=0$ and $y$ is a solution to \eqref{eq:ode} defined in its maximal existence interval $(a,b)\subseteq (0,1)$, with $y(b^-)\le \varphi(b^-)$, then necessarily $a=0$ and $y(a^+)=0$. 
\end{remark}

\medskip

We provide now a positive lower bound  for any positive solution to \eqref{eq:ode}
in an arbitrary compact subset of $(0,1)$.
\begin{lemma}
	\label{lem:delta} 
	Let $c_0 \in \mathbb{R}$ be fixed, and assume \eqref{ip:beta}.  For every $r \in (0, \tfrac12)$, 
	there exists $\delta=\delta_r \in (0,\beta) $ such that for every $c \in \mathbb{R}$, 
	with $|c-c_0| < \delta$, and for every positive solution $y_c$ to \eqref{eq:ode} in $(0,1)$ we have
	\begin{align*}
		y_c (\xi) \geq \delta \qquad \text{for every } \xi \in [r, 1-r].
	\end{align*}
\end{lemma}
\begin{proof}
	Let $r \in (0, \tfrac12)$ be fixed. Put $\mu := \min \{ h(\xi): \, \, \xi \in [\frac{r}{2},1-\frac{r}{2}] \} > 0$, $m:=\min\{\mu,\frac12\beta\}$, consider the map 
	$$
	(c,\xi,y) \mapsto (cg(\xi) - f(\xi)) \Psi(y) - h(\xi),
	$$
	which is uniformly continuous in $[c_0 - 1, c_0 + 1] \times [\frac{r}{2},1-\frac{r}{2}] \times [0,m]$. 
	For any fixed $\xi_0 \in [r, 1-r]$, by taking the limit for $\xi \to \xi_0$, and $y \to 0$, 
	then (uniformly in $c$) there exists 
	$\delta=\delta(r) \in \Big(0, \min \left\{ \Big( \tfrac{2mr}{3\kappa}
	\Big)^{\frac{1}{p+1}}, \Big( \tfrac{2m}{3\kappa}
	\Big)^{\frac{1}{p}},\frac{\beta}{2}, \frac{r}{2}  \right\} \Big)$ (see \eqref{ip:beta}), such that
	\begin{align} \label{eq:10}
		(cg(\xi) - f(\xi)) \Psi(y) - h(\xi) 
		&<  \frac{mp}{p+1}-m  = - \frac{m}{p +1}, \\
		\nonumber 
		\Psi(y) &< \frac32 \kappa |y|^p,
	\end{align}	
	whenever $| \xi - \xi_0| , | y|, | c- c_0| < \delta$.
	Now, consider the function
	\begin{align*}
		\Theta(\xi) := \Big( \delta^{p+1} 
		- \frac{2m}{3\kappa} (\xi - \xi_0) \Big)^{\frac{1}{p+1}}, 
		\quad \text{for } \xi_0 \leq \xi \leq \xi^* := \xi_0 + \frac{3\kappa}{2m} 
		\delta^{p+1}.
	\end{align*}
	By the choice of $\delta$,  we have $\xi^* <1$ and $\xi^*-\xi_0<\delta$. 
	Furthermore, $\Theta(\xi_0)=\delta$, $\Theta 
	(\xi^*)=0$, and $0 < \Theta (\xi) < \delta$ for $\xi \in (\xi_0, \xi^*)$.
	
	Now, we show that $\Theta$ is a supersolution to \eqref{eq:ode} in $(\xi_0, \xi^*)$.
	Indeed, since $\Theta (\xi) < \delta$ in $\xi \in (\xi_0, \xi^*)$ and $\xi^*-\xi_0<\delta$, by \eqref{eq:10}, we get that
	\begin{align*}
		 \dot{\Theta}(\xi) \Psi (\Theta(\xi)) &> 
		- \frac{2m}{3\kappa(p+1)} \Big( \delta^{p+1} 
		- \frac{2m}{3\kappa} (\xi - \xi_0) \Big)^{-\frac{p}{p+1}}\cdot  \\
		&\qquad \qquad \qquad \cdot
		\frac{3}{2}\kappa \Big( \delta^{p+1} 
		- \frac{2m}{3\kappa} (\xi - \xi_0) \Big)^{\frac{p}{p+1}}
		= - \frac{m}{p+1} \\
		&> (cg(\xi) - f(\xi))\Psi(\Theta(\xi))  - h(\xi) 
	\end{align*}	
	 for every $\xi \in (\xi_0, \xi^*)$ and for every $c\in \mathbb{R}$ such that $|c-c_0| < \delta$.
	 Hence, $\Theta$ is an upper solution to \eqref{eq:ode} in $(\xi_0, \xi^*)$.
	
	Therefore, if $y_c$ is a solution to \eqref{eq:ode} defined in $(0,1)$, then $y_c (\xi) \geq \delta$ for every $\xi \in [r, 1-r]$.
	Indeed, if $y_c(\xi_0) < \delta$ for some $\xi_0 \in [r, 1-r]$, then $y_c(\xi) \leq \Theta(\xi)$ in $(\xi_0, \xi^*)$ by Lemma \ref{lem:sottosol}. 
	But this implies $y_c(\xi^*)=0$, which is a contradiction given that $y_c$ is a positive solution on $(0,1)$ by assumption. 
	By the arbitrariness of $\xi_0$, the result is proved.
\end{proof}

\medskip

As a consequence of the previous lemma we can state the following convergence
result.
 
\begin{lemma}
	\label{lem:conv} Assume \eqref{ip:beta}.
	Let $\{ c_n \}_n \subset \mathbb{R}$ be a sequence converging to $c_0 \in \mathbb{R}$
	and let $\{ y_n (\xi) \}_n$ be a sequence of positive solutions to \eqref{eq:ode} in $(0,1)$ for 
	$c=c_n$. Assume there  exists a function $\ell \in C[0,1]$
    such that
    \beq\label{eq:conv}
        y_n(\xi) \le \ell(\xi) < \beta \qquad 
        \text{for every } \xi \in (0,1). 
    \eeq
    Then,  if $(y_n)_n$ pointwise converge to a function $y_0(\xi)$ in $(0,1)$,   we have
     $y_0(\xi) > 0$ for every $\xi \in (0,1)$ 
	and $y_0$ is a solution to \eqref{eq:ode} in $(0,1)$ for $c=c_0$.
\end{lemma}

\begin{proof}
	As a consequence of Lemma \ref{lem:delta}, by the arbitrariness of $r>0$ it follows $y_0(\xi)>0$
	for every $\xi \in (0,1)$. Moreover, for every $r \in (0, \tfrac12)$ we have
	\begin{align*}
		c_n g(\xi) - f(\xi) \geq \,  c_n g(\xi) - f(\xi) - \frac{h(\xi)}{\Psi(y_n(\xi))} \geq c_n g(\xi) - f(\xi) 
		- \frac{h(\xi)}{ \Psi(\delta)}
	\end{align*}
	for every $\xi \in [r, 1-r]$ and  every $n \in \mathbb{N}$.
	Thus, by the Dominated Convergence Theorem, for every $\xi, \xi^* \in [r, 1-r]$ we get that 
	\begin{align*}
		y_0(\xi^*) - y_0(\xi) 
				           &=  \int_\xi^{\xi^*}  \left( c_0 g(s) - f(s) - \frac{h(s)}{\Psi(y_0(s))} \right) \d s .
	\end{align*}
	Hence, $\dot{y}_0 (\xi) = c_0 g(\xi) - f(\xi) - \dfrac{h(\xi)}{\Psi(y_0(\xi))}$ for every $\xi \in [r, 1-r]$. The assertion follows from the  arbitrariness of 
	$r$.
\end{proof}

\begin{remark}\rm \label{rem:sottoint}
	It is easy to prove that the previous Lemma holds true even if the sequence $\{ y_n \}_n$ is defined in any 
	subinterval $(a,b) \subset (0,1)$ . 
\end{remark}	
\begin{remark}\label{rem:perona1} \rm
Note that when $\beta<+\infty$ and $\Psi(\beta^-)<+\infty$ we can extend the function $\Psi$ in the closed interval $[0,\beta]$ as a continuous function and consider problem $(P_c)$ with this extended function, allowing the solutions to assume the value $\beta$.
In this case, the assertion of Lemma \ref{lem:conv} holds true even without assuming  \eqref{eq:conv}.
\end{remark}

\medskip
\subsection{Solvability of problem $(P_c)$  (see \eqref{eq:pbm1_app})}

\par\medskip
    
We now investigate the solvability of the boundary value  problem $(P_c)$ starting by a necessary condition and the uniqueness of the solution.

\medskip
\begin{theorem}\label{th:nec} (necessary condition and uniqueness) \ Assume \eqref{ip:beta} and \eqref{ip:h01}.
If problem $(P_c)$ is solvable for some $c$, then $h_0<+\infty$ and 

\beq \label{eq:stimasotto}
c\ge \frac{1}{g(0)}\left( f(0)+(p+1)\left(\frac{h_0}{\kappa p^p}\right)^\frac{1}{p+1}\right).\eeq

Moreover, the solution is unique.

\end{theorem}

\medskip
\begin{proof}
If $h_0=+\infty$ then problem $(P_c)$ does not admit solutions for any $c$, as a consequence of Lemma \ref{lem:extrem}.

Now, for any $\sigma,\gamma\ge 0$, consider the function
\begin{align*}
		M_{\sigma, \gamma} (t) := |t|^{p +1} - \sigma |t|^{p} + \gamma, \qquad t \in \R.
	\end{align*}
	 As it is easy to check, $M_{\sigma, \gamma}$ has a minimum $m_{\sigma, \gamma}$, which has the same sign as
	\begin{align} \label{eq:sign}
		 \left( \frac{\gamma }{p^{p}} \right)^{\frac{1}{p+1}}
		 (p + 1 ) - \sigma.
	\end{align} 
Now, 
let  $cg(0)-f(0) < (p+1) \left(\dfrac{h_0}{\kappa p^p}\right)^\frac{1}{p+1}$ and  put $\sigma:=cg(0)-f(0)$, \ $\gamma:=\dfrac{h_0}{\kappa}$. If $\sigma \ge 0$, and so $\gamma>0$, the function  $M_{\sigma,\gamma}$ 
 above defined  assumes positive values for every $t\in \R$. Notice now that with this choice of $\sigma $ and $\gamma$ we have $M_{\sigma,\gamma}=\eta_0$ (see \eqref{def:eta0}). Hence, problem $(P_c)$ does not admit solutions, again in force of Lemma \ref{lem:extrem}.
Lastly, if $\sigma<0$, then
$cg(\xi)-f(\xi)<0$ for $\xi>0$ sufficiently
small, implying $\dot y(\xi)<0$, in contradiction with $y(0^+)=0$.

\smallskip
As regards the uniqueness of the solution, 
assume, by contradiction, there exists two solutions $y_1,y_2$ to problem $(P_c)$ such that $y_1(\xi_0)<y_2(\xi_0)$ for some $\xi_0 \in (0,1)$. Put  $\bar\xi:=\sup\{ \xi>\xi_0: y_1(\sigma)<y_2(\sigma) \text{ in } [\xi_0,\xi) \}$,  we have 
\begin{align*} y_2(\bar\xi)=& y_2(\xi_0)+\int_{\xi_0}^{\bar \xi} \left(cg(\xi)-f(\xi)- \frac{h(\xi)}{\Psi(y_2(\xi))} \right)\d \xi\\ > & y_1(\xi_0)+\int_{\xi_0}^{\bar \xi} \left(cg(\xi)-f(\xi)- \frac{h(\xi)}{\Psi(y_1(\xi))} \right)\d \xi=y_1(\bar \xi), \end{align*}
implying $\bar\xi=1$ and $y_2(1^-)>y_1(1^-)$, a contradiction.
\end{proof}

\bigskip

In order to achieve the existence of solutions,  the  key tool is the following result, which allows us to  reduce the solvability of  problem  $(P_c)$ to the construction of a positive subsolution to equation \eqref{eq:ode}, vanishing at 0.
    
\medskip

\begin{proposition}
	\label{prop:sottosol}
	Let $\varphi$ be a lower solution to \eqref{eq:ode} in the whole interval $(0,1)$, 
	such that $\varphi(0^+)=0$ and $\varphi(\xi) > 0$ for every $\xi \in (0,1)$.
	Then there exists a $C^1$ function $y: (0,1) \to \mathbb{R}$, solution to \eqref{eq:pbm1_app}, such 
	that $0 < y(\xi) \le \varphi(\xi)$ for every $\xi \in (0,1)$. 
\end{proposition}

\begin{proof} 
Notice that for every $\xi\in (0,1)$ we have $\dot\varphi(\xi)\le cg(\xi)-f(\xi)\le M$, where $M:=\max\{cg(\xi)-f(\xi): \ \xi \in [0,1]\}$. So there exists the limit $\varphi(1^-)\le M$.

Let us now split the proof into two cases, according to $\varphi(1^-)>0$ or $\varphi(1^-)=0$.

\smallskip
If $\varphi(1^-)>0$, let $y_n$ be the solution of equation \eqref{eq:ode} with $y_n(1)=\frac{1}{n}\varphi(1^-)$, defined in its maximal existence interval $(a_n,1]$. Such a solution exists even if $h$ is not continuous at 1, since in this case the right-hand side of equation \eqref{eq:ode} satisfies the Caratheodory assumptions (see (A2)) and $y_n$ is absolutely continuous.

 By virtue of Lemma \ref{lem:sottosol} we have $y_n(\xi)\le \varphi(\xi)$ for every $\xi\in (a_n,1]$. So, since $\dot y_n(\xi)\le M$, there exists $y(a_n^+)\le \varphi(a_n^+)<\beta$. Since $(a_n,1]$ is the maximal existence interval of the solution $y_n$, we infer $y_n(a_n^+)=0$ and then $a_n=0$ as a consequence of Lemma \ref{lem:extrem}.

 Observe now that by the uniqueness of the solution to \eqref{eq:ode} passing through a given point, we have $y_{n+1}(\xi)<y_n(\xi)$ for every $\xi\in (0,1]$. So, the sequence $(y_n)_n$ pointwise converges to a function $y_0$, with $y_0(\xi)\le \varphi(\xi)<\beta$ for every $\xi\in (0,1]$ and every $n>1$. Then, we can apply Lemma \ref{lem:conv} to derive that $y_0(\xi)>0$ for every $\xi\in (0,1)$ and $y_0$ is a solution to equation \eqref{eq:ode}. 
 
\medskip
Let us consider now the case $\varphi(1^-)=0$. In this case, put $\xi_n:=\frac{n}{n+1}$, let $y_n$ be the solution to equation \eqref{eq:ode} such that $y_n( \xi_n)=\varphi(\xi_n)$, defined in its maximal existence interval $(a_n,b_n)$, with $a_n<\xi_n<b_n \le 1$. Reasoning as above, we get $a_n=0$ and $y_n(\xi)\le \varphi(\xi)$ for every $\xi\in (0,\xi_n]$. Moreover, again by Lemma \ref{lem:sottosol} we have $\varphi(\xi)\le y_n(\xi) $ for every $\xi\in [\xi_n, b_n)$. 
Therefore, since
$y_{n+1}(\xi_n)\le\varphi(\xi_n)
=y_n(\xi_n)$,
by the uniqueness of the solution to equation
\eqref{eq:ode} through a given point, we derive that
$y_{n+1}(\xi)\le y_n(\xi)$
for every $\xi\in (0, \xi_n]$. Thus, the sequence $(y_n)_n$ pointwise converges to a function $y_0$ defined in $(0,1)$, such that $y_0(0^+)=0$.

Let us now fix $b^*<1$. For every $n$ large enough we have $b_n>b^*$ and $y_n(\xi)\le \varphi(\xi)<\beta$ for every $\xi\in (0,b^*]$. So we can apply Lemma \eqref{lem:conv} (see also Remark \ref{rem:sottoint}) to get that $y_0(\xi)>0$ in $(0,b^*)$ and it is a solution to \eqref{eq:ode} in the same interval. By the arbitrariness of $b^*$ we obtain that $y_0(\xi)>0$ in $(0,1)$ it is a solution to \eqref{eq:ode} in $(0,1)$. Finally, since $\varphi(1^-)=0$, we also have $y_0(1^-)=0$ and this concludes the proof.  
\end{proof}

\bigskip

We now state our main unified  existence theorem.

\medskip

\begin{theorem} \label{t:main-ode}
Let conditions \eqref{ip:beta}  and \eqref{ip:h01} be fulfilled with $h_0<+\infty$. Moreover, assume that $\min g>0$ and $h\in L^\infty(0,1)$.

Then,
 there exists $c^*\in \R$ such that problem $(P_c)$ admits solutions  if $c> c^*$ and it is not solvable if $c<c^*$.
 
  Moreover, put 
 \beq \label{def:sigma} \sigma_\ell:=\sup_{\xi\in (0,1)} \frac{h(\xi)}{\Psi(\ell\xi)}\eeq
  we have
\beq \label{eq:primastima} 
\min_{\xi \in [0,1]} \{c^*g(\xi)-f(\xi)\} \le  \inf_{\ell \in (0,\beta)}  (\ell+\sigma_\ell). 
 \eeq

\end{theorem}

\begin{proof} 

\smallskip
Notice that by conditions \eqref{ip:beta}  and \eqref{ip:h01} we have 
$\dfrac{h(\xi)}{\Psi(\ell\xi)}\to \dfrac{h_0}{\kappa \ell^p} < +\infty$ as $\xi\to 0^+$. So, since $h\in L^\infty(0,1)$, we deduce that $\sigma_\ell<+\infty$ for every $\ell\in (0,\beta)$.

\smallskip

Let $c>0$ be such that  $c\min g>  \max f + \ell_0+ \sigma_{\ell_0}$ for some $\ell_0\in (0,\beta)$.
Note that the linear function $y_0(\xi):=\ell_0 \xi$ is a lower-solution to equation \eqref{eq:ode}, indeed from the choice of $c$ we have
\[\dot y_0(\xi)=\ell_0< c \min g- \max f -\sigma_{\ell_0} \le cg(\xi) - f(\xi) -\frac{h(\xi)}{\Psi(\ell_0\xi)} \quad \text{ for every } \xi\in (0,1).\]
So, problem $(P_c)$ is solvable as a consequence of Proposition \ref{prop:sottosol}.

\smallskip
 Put
\[\Gamma:=\{c\in \R \ : \ \text{problem } (P_c)  \text{ has solutions}\} \]
By virtue of what we have just proved,  
 $\Gamma\ne \emptyset$.  Put 
 \(  c^*:=\inf \ \Gamma\);  by Theorem \ref{th:nec} we have  $c^*>-\infty$.
 
 Set $m_c:=\min_{\xi\in [0,1]}(cg(\xi)-f(\xi))$. Assume, by contradiction, that  $m_{c^*}> \inf_{\ell\in (0,\beta)} (\ell + \sigma_\ell)$. Since the map $c\mapsto m_c$ is continuous, we would have $m_{\tilde c}> \inf_{\ell\in (0,\beta)} (\ell + \sigma_\ell)$ for some $\tilde c<c^*$.
   Then for some $\ell_0\in (0,\beta)$ we have $\tilde c g(\xi)-f(\xi)> \ell_0+\sigma_{\ell_0}$ for every $\xi \in[0,1]$ and we can repeat the same argument above developed to infer that the linear function $y=\ell_0 \xi$ is a lower-solution and problem $P_{\tilde c}$ admits solutions, in contradiction with the definition of $c^*$.

 \smallskip
 Now,
 let $\tilde c >c^*$ be fixed and let $ c_0\in \Gamma$, with $c_0<\tilde c$. 
Moreover, let $ y_0$ be a solution of problem $(P_{c_0})$.  Of course, since $\min g>0$,  $y_0$ is a lower-solution to equation \eqref{eq:ode} for $c=\tilde c$. So, by applying again Proposition \eqref{prop:sottosol} we deduce that $(P_{\tilde c})$ is solvable.
\end{proof}

The next result provides  more explicit upper bounds for $c^*$.
Let us introduce the following quantities:
	\begin{align} \label{eq:gf1}
		H_0 := \sup_{\xi\in (0,1)} \frac{h(\xi)}{\xi^p},
	\end{align}

\beq
\label{def:mu}
\mu:=\inf_{\xi \in (0,\beta)} \frac{\Psi(\xi)}{\xi^p}.
\eeq

\smallskip

\begin{remark} \label{rem:mu} \rm Note that if $\beta<+\infty$  then $\mu>0$ by \eqref{ip:beta}. Instead, when $\beta=+\infty$ but $\Psi(\xi)\to \alpha<+\infty$ as $\xi\to +\infty$, then $\mu=0$.  
\end{remark}

\begin{corollary}\label{cor:main}
Let the same assumptions of Theorem \ref{t:main-ode} be satisfied. Moreover, assume that $\mu>0$. 

Then, if
\beq \label{eq:compat}
\beta \ge  \left (\frac{p H_0}{\mu}\right)^\frac{1}{p+1},\eeq
we have
\beq
\min_{\xi \in [0,1]}\{c^*g(\xi)-f(\xi)\} \le (p+1)\left( \frac{H_0}{\mu p^p}\right)^\frac{1}{p+1}.
\label{eq:stima2}
\eeq

Moreover, if $\beta<+\infty$ we also have
\beq \label{eq:stima1}
 \ \min_{\xi \in [0,1]}\{c^*g(\xi)-f(\xi)\}\ \le \ \beta+\frac{H_0}{\mu \beta^p}.
\eeq

\end{corollary}

\begin{proof} 
Recalling the definition of $\sigma_\ell$ (see \eqref{def:sigma}) and taking account of \eqref{eq:gf1} and \eqref{def:mu}, we have
$ \sigma_\ell \le \dfrac{H_0}{\mu \ell^p}$, so 
\[\inf_{\ell\in (0,\beta)} (\ell +\sigma_\ell) \le \inf_{\ell\in (0,\beta)} \left(\ell + \dfrac{H_0}{\mu \ell^p}\right).\]
Now, the function $\upsilon(\ell):= \ell + \dfrac{H_0}{\mu\ell^p}$, $\ell>0$, attains its minimum at the point $\ell_{\text{min}}:= (\frac{pH_0}{\mu})^\frac{1}{p+1}$. So, if \eqref{eq:compat} holds true, we have 
\[ \inf_{\ell\in (0,\beta)} (\ell + \dfrac{H_0}{\mu \ell^p})=\upsilon(\ell_{\text{min}})= (p+1)\left(\frac{H_0}{\mu p^p}\right)^\frac{1}{p+1}. \]
and the assertion follows from Theorem \ref{t:main-ode}.

\smallskip
Moreover, if $\beta<+\infty$, we also have 
\[ \inf_{\ell\in (0,\beta)} \left(\ell + \dfrac{H_0}{\mu \ell^p}\right) \le \upsilon(\beta)\] 
and estimate \eqref{eq:stima1} follows again from Theorem \eqref{t:main-ode}.
\end{proof}

\medskip
In Theorem \ref{t:main-ode} and Corollary \ref{cor:main} we have assumed $\min g>0$ and $h\in L^\infty$. When $\beta=+\infty$ these conditions can be weakened and the upper bound for $c^*$ can be improved, as we show in the following result.

\begin{theorem}
\label{t:infinite} Let $\beta=+\infty$. Assume \eqref{ip:beta} and \eqref{ip:h01} with $h_0<+\infty$. 

Put
\beq\label{def:sigmaint}
\Sigma_\ell:=\sup_{\xi\in (0,1)} \fint_0^\xi \frac{h(s)}{\Psi(\ell s)} \d s.
\eeq
Then, if $\dis\int_0^\xi g(s) \d s>0$ for  every $\xi>0$
the same conclusion of Theorem \ref{t:main-ode} holds true, with
\beq
\min_{\xi \in [0,1]}\left\{ \fint_0^\xi \left( c^*g(s) - f(s)\right) \d s \right\}\le  \inf_{\ell>0} (\ell +\Sigma_\ell).
\label{eq:stima2nuova}
\eeq

\end{theorem}

\begin{proof} First of all, note that since $h_0<+\infty$, $\Psi$ is increasing and $h\in L^1(0,1)$,
we have that $\Sigma_\ell<+\infty$ for every $\ell>0$.

Put
\beq \label{def:integrgf}
{\mathcal G}_0:=\inf_{\xi\in (0,1)} \fint_0^\xi g(s) \d s \ , \ {\mathcal F}_0:=\sup_{\xi\in (0,1)} \fint_0^\xi f(s) \d s \ , \
\eeq
 fix a value $c>0$ such that $c{\mathcal G_0} > {\mathcal F_0} +\ell_0 + 
\Sigma_{\ell_0}$ for some $\ell_0>0$.
Put $\varphi(\xi):=\ell_0\xi$, we have
	\[ \varphi(\xi) \le \int_0^\xi \left( cg(s)-f(s) - \frac{h(s)}{\Psi(\varphi(s))} \right) \d s .\]

	Therefore, put 
	\beq \label{def:chi} \chi(\xi):=\dis\int_0^\xi \left( cg(s) - f(s) -\frac{h(s)}{\Psi(\varphi(s))} \right)  \d s,\eeq we have
	\[\dot\chi(\xi) = cg(\xi) - f(\xi) -\frac{h(\xi)}{\Psi(\varphi(\xi))}  \le cg(\xi) - f(\xi) -\frac{h(\xi)}{\Psi(\chi(\xi))} \quad \text{ for every } \xi \in (0,1)\]
	that is, $\chi$ is a lower solution for equation \eqref{eq:ode}, satisfying $\chi(0)=0$ and $\chi(\xi)\ge \varphi(\xi)>0$ for every $\xi\in (0,1)$. 
	So, problem $(P_c)$ is solvable as a consequence of Proposition \ref{prop:sottosol}.
	
	\smallskip

Now, put $\Gamma:=\{c\in \R: \ (P_c) \text{ is solvable}\}$,	and $c^*:=\inf \Gamma$. By means of a similar argument to that used in the proof of Theorem \ref{t:main-ode} we can deduce that \eqref{eq:stima2nuova} is satisfied.

Finally, let us prove that $\Gamma$ is connected. To this aim, 
 let $\tilde c >c^*$ be fixed and let $ c_0\in \Gamma$, with $c_0<\tilde c$. 
 Moreover, let $ y_0$ be a solution of problem $(P_{c_0})$. 
 Since ${\mathcal G}_0>0$, we have that $\int_0^\xi g(s) \d s >0$ for every $s>0$. So,
 \[ y_0(\xi)=\int_0^\xi \left(c_0g(s)-f(s)-\dfrac{h(s)}{\Psi(y_0(s))}\right) \d s
 \le \int_0^\xi \left(\tilde c g(s)-f(s)-\dfrac{h(s)}{\Psi(y_0(s))}\right) \d s\]
 Hence, put 
 \[ \upsilon(\xi):= \int_0^\xi \left(\tilde c g(s)-f(s)-\dfrac{h(s)}{\Psi(y_0(s))}\right) \d s\]
we have that $\upsilon$ is 
 a lower-solution to equation \eqref{eq:ode} for $c=\tilde c$, satisfying $\upsilon(0)=0$ and $\upsilon(\xi)\ge y_0(\xi)>0$ for every $\xi\in (0,1)$. Therefore, by applying again Proposition \eqref{prop:sottosol} we deduce that $(P_{\tilde c})$ is solvable.

\end{proof}

Similarly, to what we have done above, we now provide a more explicit upper bound for $c^*$ as a consequence of Theorem \ref{t:infinite}.

\begin{corollary}\label{cor:infinite}
 Let $\beta=+\infty$. Assume \eqref{ip:beta} and \eqref{ip:h01} with $h_0<+\infty$. 
Put 
\beq \label{def:H0}
{\mathcal H}_0:= \sup_{\xi\in (0,1)}\fint_0^\xi \frac{h(s)}{s^p}\d s .
\eeq

Then, if $\mu>0$ (see \eqref{def:mu}) and $\dis\int_0^\xi g(s) \d s>0$ for  every $\xi>0$, we have
\beq 
\min_{\xi \in [0,1]}\left\{ \fint_0^\xi \left( c^*g(s) - f(s)\right) \d s \right\}\le (p+1) \left( \frac{\mathcal H_0}{\mu p^p}\right)^\frac{1}{p+1}.
\label{eq:stima2int}
\eeq
\end{corollary}

\begin{proof} 
Recalling the definition of $\Sigma_\ell$ (see \eqref{def:sigmaint}) and taking account of \eqref{def:H0} and \eqref{def:mu}, we have
$ \Sigma_\ell \le \dfrac{\mathcal{H}_0}{\mu \ell^p}$, so 
\[\inf_{\ell>0} (\ell +\Sigma_\ell) \le \inf_{\ell>0} \left(\ell + \dfrac{\mathcal{H}_0}{\mu \ell^p}\right).\]
Now, the function $\upsilon(\ell):= \ell + \dfrac{\mathcal{H}_0}{\mu\ell^p}$, $\ell>0$, attains its minimum at the point $\ell_{\text{min}}:= \left(\frac{p\mathcal{H}_0}{\mu}\right)^\frac{1}{p+1}$. So, 
\[ \inf_{\ell>0} \left(\ell + \dfrac{\mathcal{H}_0}{\mu \ell^p}\right)=\upsilon(\ell_{\text{min}})= (p+1)\left(\frac{\mathcal{H}_0}{\mu p^p}\right)^\frac{1}{p+1} \]
and the assertion follows from Theorem \ref{t:infinite}.

\end{proof}

\begin{remark}\rm \label{rem:comparison}
Note that estimate \eqref{eq:stima2int} has the same structure of estimate \eqref{eq:stima2}, but the involved quantities  are different. More precisely, in the case $\beta=+\infty$ the estimate is sharper since we can use as a lower solution the function $\chi$ defined in \eqref{def:chi} which allows us to use the integral average.  Such a lower solution is not suitable in the case $\beta<+\infty$, since it is not guaranteed that $\chi(\xi)<\beta$ for every $\xi\in (0,1)$.

\end{remark}

\smallskip

\subsection{Admissibility of the threshold speed $c^*$}

\bigskip
We now address the question about the admissibility of the threshold speed $c^*$, that is to establish if the half-line $\Gamma$ of the admissible speeds is closed. To this aim, the natural approach is to take a decreasing sequence $(c_n)_n$ in $\Gamma$ and show that the sequence $(y_n)_n$ of the (unique) solutions of problem $(P_{c_n})$ satisfies the uniform upper bound \eqref{eq:conv} and  pointwise converges in $(0,1)$, in order to apply Lemma \ref{lem:conv}.

\medskip
We first show that the pointwise convergence (up to a subsequence) is a consequence of \eqref{eq:conv}.

\medskip
\begin{lemma} \label{lem:conv2g}
Let all the assumptions of Theorem \ref{t:main-ode} be satisfied, with $h_0<+\infty$. 
 
Let $(c_n)_n$ be a decreasing sequence converging to $c^*$ and let $y_n$ be the (unique) solution of problem $(P_{c_n})$. Suppose that \eqref{eq:conv} holds true. 

Then, there exists a subsequence, labeled again $(y_n)_n$, pointwise convergent in $(0,1)$ to a positive solution $\zeta_0$ of equation \eqref{eq:ode}, satisfying $\zeta_0(0^+)=0$. So, problem $(P_{c^*})$ admits a solution.
\end{lemma}

\smallskip

\begin{proof}
Put 
\beq \label{df:m} m:=\min_{(\xi,c)\in [0,1]\times [c^*,c_1]} (cg(\xi)-f(\xi)).\
\eeq

Let  \((r_k)_k\) be a decreasing sequence  converging to 0, with \(r_1<\frac12\), and put \(I_k:=[r_k, 1-r_k]\). Of course, \(I_k\subset I_{k+1}\) and \((0,1)=\dis \cup_{k\ge 1} I_k \).
 
By Lemma \ref{lem:delta}, there exists a value \(\delta_{r_1}\in (0,\beta)\) such that 
\[ c_n g(\xi)-f(\xi) \ge c_n g(\xi)-f(\xi)-\frac{h(\xi)}{\Psi(y_n(\xi))} \ge 
c_n g(\xi)-f(\xi)-\frac{h(\xi)}{\Psi(\delta_{r_1})} \ , \]  for every  \ $ \xi\in I_1$ and $n\in \N$.
Therefore, by \eqref{df:m} we have
\begin{equation}\label{eq:bound}  m-\frac{\|h\|_\infty}{\Psi(\delta_{r_1})}\le \dot y_n(\xi) \le (|c_1|+|c^*|) \max|g| + \max|f| , \quad \text{ for every } \xi\in I_1, \ n \ge \bar n\end{equation}
from which we deduce the equicontinuity  in \( I_1\) of the sequence of functions \((y_n)_n\).
Moreover, by \eqref{eq:conv}
the sequence  \((y_n)_n\) is  equibounded in \( I_1\). Then, we can apply  the Ascoli-Arzel\`a Theorem to derive that there exists  a subsequence \((y_n^{(1)})_n\) which uniformly converges to a certain function \(y_0^{(1)}\) in  \( I_1\).

\smallskip
Let us consider now the interval \( I_2 \supset I_1\). By means of the same reasoning, we infer the existence of a   further subsequence  \((y_n^{(2)})_n\)  which 
uniformly converges to a function \(y_0^{(2)}\) in   \(I_2\). Moreover, we have 
\(y_0^{(2)}(\xi)=y_0^{(1)}(\xi)\) for every \(\xi\in I_1\).

Proceeding by this diagonal argument, one shows that for all \(k\in \N\)  the sequence \((y_n^{(k)})_n\) admits a subsequence \((y_n^{(k+1)})_n\) which uniformly  converges to a function \(y_0^{(k+1)}\) in  \( I_{k+1}\), and  \(y_0^{(k+1)}(\xi)=y_0^{(k)} (\xi)\) for all \( \xi\in I_k\). 

Finally, let us define \(\zeta_0:(0,1)\to \R\), as \(\zeta_0(\xi)=y_0^{(k)}(\xi)\) if  \(\xi\in I_k\). By what we have just observed,  \(\zeta_0\) is a well-defined function. Moreover, in each interval \(I_k\) the function \(\zeta_0\) is uniform limit of the sequence of solutions \((y_n^{(k)})_n\) of problem \eqref{eq:pbm1_app} for \(c=c_n\). So, by applying Lemma \ref{lem:conv} we deduce 
that \(\zeta_0\) is a solution of equation \eqref{eq:ode} for \(c=c^*\) in the interval \(I_k\). By the arbitrariness of \(k\) we conclude that \(\zeta_0\) is a positive solution on the whole interval \((0,1)\).

\medskip

Observe now that, directly from
\eqref{eq:ode}, we have
\[
\dot y_n(\xi)\le c_n g(\xi)-f(\xi)
\qquad\text{for every }\xi\in(0,1).
\]
Since $y_n(0^+)=0$ and $(c_n)_n$
is bounded, there exists $C>0$,
independent of $n$, such that
\[
0<y_n(\xi)\le C\xi
\qquad\text{for every }\xi\in(0,1).
\]
Consequently,
$0\le\zeta_0(\xi)\le C\xi$,
and hence $\zeta_0(0^+)=0$.

Finally,   all the assumptions of  Proposition \ref{prop:sottosol} are satisfied by the function \(\zeta_0\) and we conclude that  problem $(P_{c^*})$ admits a solution.
\end{proof}

\begin{remark} \rm \label{rem:PM}
\rm Recalling what we observed in Remark \ref{rem:perona1}, we have that when $\beta<+\infty$ and $\Psi(\beta^-)<+\infty$, the assertion of Lemma \ref{lem:conv2g} holds even without assuming  \eqref{eq:conv}, provided we allow a continuation of $\Psi$ in the closed interval $[0,\beta]$ and consider  problem $(P_c)$ with this extended function.  So, in this case $c^*$ is admissible, since the sequence $(y_n)_n$ of the solutions to problems $(P_{c_n})$ is trivially equibounded from $\beta$ and consequently it is equicontinuous too.
\end{remark}

\medskip

In view of the previous Lemma, in order to ensure that $c^*$ is admissible, it suffices to give some sufficient conditions guaranteeing the uniform upper bound \eqref{eq:conv}.

\medskip

The first result in this direction is the following.

\begin{theorem} \label{th:adm1}
Assume \eqref{ip:beta}  and \eqref{ip:h01} with $h_0<+\infty$. Moreover,  suppose $\min g>0$ and $h\in L^\infty(0,1)$.

 Then, if
 \beq M^*:=\max_{\xi\in [0,1]} \left\{ \int_0^\xi [c^*g(s)-f(s)] \d s\right\} < \beta  \label{ip:max}
 \eeq
 problem \eqref{eq:pbm1_app} admits a solution also for $c=c^*$.

\end{theorem}

\begin{proof} 

Let  $(c_n)_n $ be a decreasing sequence in $\Gamma$ converging to $c^*$.
Of course, the sequence of the integral functions $\left(\dis\int_0^\xi [c_n g(s)-f(s)]\d s\right)_n$ uniformly converges to the function $\xi\mapsto \dis\int_0^\xi [c^* g(s)-f(s)] \d s $ in $[0,1]$, so put 
\[ M_n:=\max_{(\xi,c)\in [0,1]\times [c^*,c_n]} \left\{\int_0^\xi[ cg(s)-f(s)]\d s\right\}\]
we have that the sequence $M_n \to M^*$.
Hence, by \eqref{ip:max} we get $M_{\bar n} < \beta$ for some $\bar n$ large enough.

\smallskip
Let  \(y_n\) be the solution of problem  \eqref{eq:pbm1_app} for \(c=c_n\). 
Since 
$\dot y_n(\xi)\le c_n g(\xi)-f(\xi)$, we have $y_n(\xi) \le M_{\bar n}$ for every $n \ge \bar n$ and the assertion follows from Lemma \ref{lem:conv2g}.
\end{proof}

The previous result is immediately applicable to the case $\beta=+\infty$ (whatever $\Psi(+\infty)$ may be), since \eqref{ip:max} in this case is trivially satisfied. 
 On the contrary, this result does not appear  to be very useful in the case $\beta<+\infty$, because the value of $c^*$ is generally not known.

\medskip
The following result gives another sufficient condition to the admissibility of $c^*$, which does not involve directly the value $\beta$.

\begin{proposition}\label{th:adm2} Let $\beta<+\infty$. 
Assume \eqref{ip:beta} with $\Psi(\beta^-)=+\infty$ and \eqref{ip:h01} with $h_0<+\infty$. Moreover,  suppose $\min g >0$ and $h\in L^\infty(0,1)$.

 Then, if
 \beq \min_{\xi\in [0,1]} \{ c^*g(\xi)-f(\xi)\} >0  \label{ip:min}
 \eeq
 problem $(P_{c^*})$ admits a solution.
 \end{proposition}
 
 \medskip
 \begin{proof}
 Let  $(c_n)_n $ be a decreasing sequence in $\Gamma$ converging to $c^*$ and let $y_n$ be the corresponding solution of problem  $(P_{c_n})$.
 
Put $M_n:=\dis\max_{\xi\in [0,1]} y_n(\xi)$ and let $\xi_n:=\min\{\xi\in [0,1]: y_n(\xi)=M_n\}>0$. Finally, set $m^*:=\min_{\xi\in [0,1]} \{ c^*g(\xi)-f(\xi)\} $.

\smallskip
From equation \eqref{eq:ode} we have 
$ 0=\dot y(\xi_n)= c_n g(\xi_n) - f(\xi_n) - \dfrac{h(\xi_n)}{\Psi(M_n)}$, so
\[ \frac{h(\xi_n)}{\Psi(M_n)} = c_n g(\xi_n) - f(\xi_n) \ge c^*  g(\xi_n) - f(\xi_n) \ge m^*\]
yielding
\[ \Psi(M_n)\le \frac{h(\xi_n)}{m^*}\le \frac{\|h\|_\infty}{m^*}.\]
So, 
\[ y_n(\xi) \le M_n \le \Psi^{-1}\left(\frac{\|h\|_\infty}{m^*} \right) <\beta \quad \text{ for every } \xi \in [0,1]\]
and \eqref{eq:conv} is satisfied.
 \end{proof}

\bigskip
From condition \eqref{ip:max} it is clear that the presence of the convective term can influence the admissibility of $c^*$ when $\beta<+\infty$. 
The next result provides a sufficient condition for the solvability of problem $(P_{c^*})$.

\bigskip
\begin{theorem}\label{th:adm3} Let $\beta<+\infty$. 
Assume \eqref{ip:beta} with $\Psi(\beta^-)=+\infty$  and \eqref{ip:h01} with $h_0<+\infty$. Moreover,  suppose $\min g >0$ and $h\in L^\infty(0,1)$.

 \smallskip
 Then, problem $(P_{c^*})$ is solvable if one of the following conditions is satisfied:

 \beq \label{ip:suff0} f(\xi)\equiv 0; \eeq
 
\beq \label{ip:suff2}  \frac{f(\xi)}{g(\xi)} <  \frac{f(0)}{g(0)}  \quad \text{ for every } \xi>0;
\eeq 

\beq  \label{ip:suff1} c^*>\frac{f(0)}{g(0)} \quad \text{ and } \quad   \frac{f(\xi)}{g(\xi)} \le  \frac{f(0)}{g(0)} \ \text{ for every } \xi >0. \eeq
 
\end{theorem}

\begin{proof}
 Let  $(c_n)_n $ be a decreasing sequence  converging to $c^*$
and  
let $y_n$ be the corresponding solution of problem  $(P_{c_n})$.
Put $M_n:=\dis\max_{\xi\in [0,1]} y_n(\xi)$ and let $\xi_n:=\min\{\xi\in [0,1]: y_n(\xi)=M_n\}>0$. 

\smallskip
First assume \eqref{ip:suff0}. By Remark \eqref{rem:rem1} we have $c_n > 0$ for every $n$. Since
 \( c_n g(\xi_n) = \dfrac{h(\xi_n)}{\Psi(M_n)}\),  we have \[\Psi(M_n)=\frac{h(\xi_n)}{c_n g(\xi_n)} \le \frac{\|h\|_\infty}{c_n \min g}.\]
Moreover, we have $M_n=y(\xi_n)\le \dis\int_0^{\xi_n} c_ng(s) \d s \le c_n
\|g\|_{L^1}$. Therefore,
\beq M_n \Psi(M_n) \le \frac{\|h\|_\infty \|g\|_{L^1}}{\min g }=:C_0 \quad \text{ for every } n\in \N. \label{eq:chi}\eeq
Consider now the function $\chi(s):=s\Psi(s)$, for $s\in [0,\beta)$. Since $\Psi$ is strictly increasing with $\Psi(\beta^-)=+\infty$, the same holds true for the function $\chi$. Hence from \eqref{eq:chi} we have $M_n\le \chi^{-1} (C_0)<\beta$. Therefore, \eqref{eq:conv} holds true and the assertion follows from Lemma \ref{lem:conv2g}.

\smallskip
Instead, if \eqref{ip:suff2} is fulfilled, we have
 \[ c_n g(\xi_n) - f(\xi_n) = \frac{h(\xi_n)}{\Psi(M_n)}.\]
Let us assume, by contradiction, $\dis \limsup_{n\to +\infty} M_n = \beta$. So, passing to a subsequence, we have  $\xi_n\to \xi_0\in [0,1]$ and
\[ 0=\dis\lim_{n\to +\infty} (c_n g(\xi_n)-f(\xi_n)) = c^* g(\xi_0)-f(\xi_0). \]

Since by \eqref{eq:stimasotto} and \eqref{ip:suff2} we have $c^*\ge \dfrac{f(0)}{g(0)}> \dfrac{f(\xi)}{g(\xi)}$   for every $\xi>0$, we infer $\xi_0=0$. Therefore, $\xi_n\to 0$ and
\[ M_n=y_n(\xi_n)\le \int_0^{\xi_n} [c_ng(s)-f(s)]\d s \le \xi_n (c_1 \max|g|+\max|f|)\]
implying $M_n\to 0$, in contradiction with the position $\limsup_{n\to +\infty} M_n=\beta$. Therefore, \eqref{eq:conv} holds true and the assertion follows from Lemma \ref{lem:conv2g}.

\medskip
Finally, assume
 \eqref{ip:suff1} is fulfilled. In this case  we have 
\[ c^*g(\xi)-f(\xi) \ge  \min g \left(c^*- \frac{f(\xi)}{g(\xi)}\right)\ge  \min g \left(c^*- \frac{f(0)}{g(0)}\right) >0 \quad \text{ for every } \xi\ge 0\]
so the assertion follows again from Proposition \eqref{th:adm2}.

\end{proof}

\medskip

\section{Main results}
\label{sec:mainPDE}

\medskip
This section is devoted to state our main results concerning the existence, uniqueness and estimate of the threshold speed for t.w.s. to equation \eqref{eq:eq1}, combining  Proposition \ref{prop:prop8} and the analysis carried out in the previous section. 

\smallskip
Indeed, let $\alpha:=\inf I_0$ (where recall that $I_0$ is the largest  interval where $\Phi$ is defined and strictly increasing). Let 
\beq\beta:=|\Phi(\alpha^+)| \le +\infty, \label{def:beta}\eeq
\noindent
put $\Psi:[0,\beta)\to [0,|\alpha|)$ be defined by \[\Psi(s):= |\Phi^{-1}(-s)|.\]
When $\beta<+\infty$ and
$\Psi(\beta^-)<+\infty$, the extension
of $\Psi$ to $\beta$ is implicitly used in the
reconstruction of traveling wave
profiles only if $\alpha\in I_0$.
Otherwise, solutions of the singular
problem are required to satisfy
$y(\xi)<\beta$ for every $\xi\in(0,1)$.
In any case, $\Psi$ is a continuous strictly increasing operator satisfying \eqref{ip:beta} for \beq \label{eq:choice} p:=\frac{1}{q} \quad \text{ and  } \quad  \kappa:=\lambda_0^{-\frac{1}{q}}.\eeq
Moreover, set  
\[ h(\xi):=\rho(\xi)d(\xi), \ \text{ for } \xi\in (0,1); \quad h(0):=0.\]
By assumptions (A3), (A4) and \eqref{ip:prodotto} we deduce that $h\in C([0,1))\cap L^1(0,1)$  and 
  assumption \eqref{ip:h01-intro} implies that \eqref{ip:h01} holds true with $h_0=k_0^\frac{1}{q}$.

\smallskip
So, the solvability of problem $(P_c)$ with these choices for $h$ and $\Psi$ is equivalent to the existence of t.w.s. and all the results stated in the previous section are applicable to this situation.  In particular, 
 Theorem \ref{t:nec_intro} and Theorem \ref{t:main-pde} are immediate consequences of Theorem \ref{th:nec} and Theorem \ref{t:main-ode}.

\medskip
We now provide an explicit upper bound for $c^*$, valid when $\min g>0$ and $d\rho\in L^\infty$:

\begin{corollary}\label{cor:finitePDE}
Assume \eqref{ip:beta-intro}-\eqref{ip:h01-intro} with $k_0<+\infty$.  Moreover, assume that $\min g>0$ and $d\rho\in L^\infty$.

Put 
\beq \label{def:cor}
 K_0:= \sup_{\xi\in (0,1)} \frac{(\rho(\xi)d(\xi))^q}{\xi}, \quad
	\nu:=\sup_{s \in (0,|\alpha|)} \frac{|\Phi(-s)|}{s^q}.
\eeq 

Then, if
\beq \label{eq:compatPDE}
\beta > \left (\frac{\nu K_0}{q^q}\right)^\frac{1}{q+1},\eeq
we have
\beq
\min_{\xi \in [0,1]}\{c^*g(\xi)-f(\xi)\} \le \frac{q+1}{q}( q \nu K_0)^\frac{1}{q+1}
\label{eq:stimacor1}\eeq

Moreover, if 
 $\beta<+\infty$, we also have
\beq \label{eq:stima1PDE}
\min_{\xi \in [0,1]}\{c^*g(\xi)-f(\xi)\} \le  \beta+\left(\frac{\nu K_0}{ \beta}\right)^\frac{1}{q}.
\eeq

\end{corollary}

\medskip
\begin{proof}
Taking account of \eqref{eq:choice} and the definition of $h$, we have that 
 $K_0=H_0^q$ (see \eqref{eq:gf1}) and $\nu=\mu^{-q}$ (see \eqref{def:mu}). So, the conclusion immediately follows from Corollary \ref{cor:main}.
\end{proof}

\medskip

As regards the possible improvement of the assumptions when $\beta=+\infty$, the following result is an immediate consequence of  Theorem \ref{t:infinite}.

\medskip

\begin{theorem}
\label{t:newPDE} 
Let $\beta=+\infty$. 
Assume \eqref{ip:beta-intro}-\eqref{ip:h01-intro} with $k_0<+\infty$. 

Put 
\[ \Omega_\ell :=
\sup_{\xi\in (0,1)} \fint_0^\xi \frac{d(s)\rho(s)}{|\Phi^{-1}(-\ell s)|} \d s, \quad \text{ for } \ell>0.
 \] 
Then, if  $\dis\int_0^\xi g(s)  d s >0$ for every $\xi>0$  
the same conclusion of Theorem \ref{t:main-pde} holds true, with
\beq
\min_{\xi \in [0,1]}\left\{ \fint_0^\xi \left( c^*g(s) - f(s)\right) \d s \right\}\le  \inf_{\ell>0} (\ell +\Omega_\ell).
\label{eq:stimaintnuova}
\eeq
\end{theorem}

\medskip
Finally, the following Corollary provides a more explicit upper bound for $c^*$ in the case $\beta=+\infty$, provided that $\nu<+\infty$ (see \eqref{def:cor}).

\medskip
\begin{corollary}
Let $\beta=+\infty$. 
Assume \eqref{ip:beta-intro}-\eqref{ip:h01-intro} with $k_0<+\infty$. 
Put 
\[ {\mathcal K}_0:= \sup_{\xi\in (0,1)}\left(\fint_0^\xi \frac{d(s)\rho(s)}{s^\frac{1}{q}}\d s\right)^q\]

Then, if  ${\mathcal G_0}>0$ and $\nu<+\infty$.
we have

\beq
\min_{\xi \in [0,1]}\left\{ \fint_0^\xi \left( c^*g(s) - f(s)\right) \d s \right\}\le \frac{q+1}{q} (q\nu {\mathcal K_0})^\frac{1}{q+1}.
\label{eq:stima2final}
\eeq
\end{corollary}

\bigskip
Finally, let us consider the question of the admissibility of the critical speed $c^*$. 

We start from the case when
$\alpha>-\infty$, $\beta<+\infty$
and $\alpha\in I_0$
(as for the Perona-Malik operator). We have already noted in Remark \ref{rem:PM} that in this case the speed $c^*$ is admissible.

\medskip
By applying Theorems \ref{th:adm1} and  \ref{th:adm2} we can deduce the following result.

\begin{corollary}\label{th:cstar_tws1}
Assume that \eqref{ip:beta-intro}- \eqref{ip:h01-intro}, with $k_0<+\infty$. Moreover, suppose $\min g>0$ and $\rho\cdot d\in L^\infty(0,1)$.

 Then, equation \eqref{eq:eq1} admits a t.w.s. with speed $c^*$ if one of the following conditions is satisfied:
\beq \label{ip:max_tws} \max_{\xi\in [0,1]} \left\{  \int_0^\xi [c^*g(s)-f(s)]\d s\right\}<\beta\eeq

or 

\beq \label{ip:min_tws}  \alpha=-\infty,\ \beta<+\infty, \quad \text{ and } \quad \min_{\xi\in [0,1]} \left\{ c^*g(\xi)-f(\xi)\right\}>0. \eeq

\end{corollary}

Note that when $\beta=+\infty$, condition \eqref{ip:max_tws} is trivially satisfied, so the admissibility of $c^*$ is guaranteed.

Instead, in the saturating case (i.e. $\beta<+\infty$ and $\alpha=-\infty$)
the inequality in \eqref{ip:min_tws} is not trivial to verify, since $c^*$ is unknown in general. So we can use the following sufficient condition, consequence of Theorem \ref{th:adm3}.

\begin{corollary} \label{cor:2}
Assume that \eqref{ip:beta-intro}- \eqref{ip:h01-intro}, with $k_0<+\infty$. Moreover, suppose $\min g>0$ and $\rho d\in L^\infty(0,1)$.

Then, if   $\alpha=-\infty,\ \beta<+\infty$ \eqref{eq:eq1} admits a t.w.s. with speed $c^*$ if one of conditions  \eqref{ip:suff0}, \eqref{ip:suff2} or \eqref{ip:suff1} is satisfied. 

\end{corollary}

\begin{remark} \rm \label{rem:stime}
Let us now examine the quantity on the left-hand side of the estimates
\eqref{eq:primastimaintro}, \eqref{eq:stimacor1} and \eqref{eq:stima1PDE}. Of course, the computation of the minimum is trivial when $g$ is constant or $f\equiv 0$. Moreover, note that if $f(0)\ge 0$, then from \eqref{eq:stimasotto-intro} we infer $c^*\ge 0$, hence
\[ c^* \min g  - \max f \le \min_{\xi\in [0,1]} \{ c^*g(\xi) - f(\xi)\}\]
so in those estimates we can replace the quantity  $\min_{\xi\in [0,1]} \{ c^*g(\xi) - f(\xi)\}$ with the value $c^*\min g  - \max f$, obtaining an explicit upper bound for $c^*$.

The same argument holds true as regards the quantity on the left-hand side of the estimates \eqref{eq:stimaintnuova} and \eqref{eq:stima2final}: if 
$f(0)\ge 0$, then  again from \eqref{eq:stimasotto-intro} we infer $c^*\ge 0$, so   (see \eqref{def:integrgf})
\[ c^* {\mathcal G}_0 - {\mathcal F}_0 \le \min_{\xi \in [0,1]}\left\{ \fint_0^\xi \left( c^*g(s) - f(s)\right) \d s \right\}\]
and we can put the quantity $c^* {\mathcal G}_0 - {\mathcal F}_0$ on the left-side of those estimate, obtaining an explicit upper bound for $c^*$.

\end{remark}

\medskip

\section{Applications to some special cases.}
\label{sec:ex}
\medskip\noindent
In this section we apply our results to some special cases of operators $\Phi$ and provide a comparison with some  analogous results available in the literature. For the sake of simplicity, we limit ourselves to present the estimates for $c^*$ in the case $g \equiv 1$.

\medskip

$\bullet$ \ {\em mean curvature operator} \ $\Phi(s):=\dfrac{s}{\sqrt{1+s^2}}$. 

\smallskip
In this case we have $q=1$, $\beta=1$ and $\Phi^{-1}(\tau)=\frac{\tau}{\sqrt{1-\tau^2}}$. So, for every $\ell\in (0,1)$ we have
\( \omega_\ell\le \dfrac{K_0}{\ell} \) (see \eqref{def:omega} and \eqref{eq:S0}). Therefore, 
\[ \inf_{\ell\in (0,1)} (\ell +\omega_\ell) \le \inf_{\ell\in (0,1)} (\ell + \dfrac{K_0}{\ell}) =\begin{cases} 2\sqrt{K_0} & \text{ if } K_0\le 1 \\ K_0+1 & \text{ if } K_0>1.\end{cases}\]
implying
\[ c^*\le \begin{cases}  \max f +2\sqrt{K_0} & \quad \text{ if } K_0\le 1, \\ \\
  \max f + K_0 +1  & \quad \text{ if } K_0> 1.\end{cases} \]

 The existence of t.w.s. solutions for this model has been also considered in \cite{GS} for $g\equiv 1$,  under the additional conditions 
 $d_0 \leq d(\xi) 
 \le d_1$ for every $\xi \in [0,1]$, for some  $d_0, d_1 >0$ (so excluding the possible occurrence of degenerate diffusion), and $\rho$ locally Lipschitz at the endpoints 0 and 1.

In \cite{GS} it is stated the following result (see Theorem 1.1):
\smallskip

\textit{
	If there exists $M>0$ such that 
	\begin{align} \label{add}
		 \rho(\xi) d(\xi) \leq \frac{M\xi}{\sqrt{1- \min\{ M, 1 \} \xi^2}}
	\qquad \text{for every } \xi \in [0,1),
	\end{align}
	then there exists $c^* \in \mathbb{R}$ with
	\begin{align} \label{cstar}
		2\sqrt{d(0) \rho'(0)} + f(0) \leq c^* \leq 2 \sqrt{M} + \max \limits_{\xi \in [0,1]} f(\xi)
	\end{align}
	such that a t.w.s. exists if and only if $c \geq c^*$.}	 

\smallskip

However, the proof provided therein actually establishes existence only for speeds strictly greater than $c^*$, without addressing the admissibility of the critical speed itself. As for the estimate \eqref{cstar}, note 
it is the same as \eqref{eq:stimacor1} for $M=K_0$ and our definition of $K_0$ (see \eqref{def:cor}) implies that \eqref{add} holds with $M=K_0$. So, with this regard the estimate in \cite{GS} is more general.

\medskip

 $\bullet$ \ {\em relativistic operator} \ $\Phi(s):=\dfrac{s}{\sqrt{1-s^2}}$.

\smallskip 
  Also in this case we have $q=1$, but $\beta=+\infty$ and $\nu=+\infty$ (see \eqref{def:cor}). So, we cannot use Corollary \ref{cor:finitePDE}. But note that 
$\Phi^{-1}(\tau)=\dfrac{\tau}{\sqrt{1+\tau^2}}$ and 
\[\sup_{\xi\in (0,1)} \frac{\xi}{|\Phi^{-1}(\ell \xi)|}= \sup_{\xi\in (0,1)}\frac{\sqrt{1+\ell^2\xi^2}}{\ell}= \frac{\sqrt{1+\ell^2}}{\ell} \]

So, 
$\omega_\ell \le K_0   \dfrac{\sqrt{1+\ell^2}}{\ell}$,
implying that 
$\dis \inf_{\ell>0} (\ell +\omega_\ell) \le 1 + \sqrt 2 K_0.$ Therefore, 
\[ c^*\le  \max f + 1 + \sqrt 2 K_0. \]

	\medskip
 The study of the relativistic case, for some specific diffusion operators, has  been studied in  \cite{DGZ}, where the authors considered equation \eqref{eq:eq1} with  $g\equiv 1$ and
$f\equiv 0$, with   \[
	\Phi (\xi) = \frac{|\xi|^{\frac{\sigma}{r} - 1} \xi }{(1-|\xi|^\sigma)^{\frac1r}}.
\] 

In our notation, this corresponds to the situation where $\alpha = -1$, $\beta=+\infty$ and $\nu=+\infty$. 
In order to provide a simple comparison with our results, we limit ourselves to the notable case of $d=1$ and $\sigma=r=2$, corresponding to the classical relativistic case. In this particular setting, 
Theorem \ref{t:main-pde} provides the following estimate for $c*$: 
\[
	2\sqrt{k_0}  \leq c^* \le 1+ \sqrt 2 K_0
\]
On the other hand, in \cite[Theorem 12]{DGZ} the estimate is
\[ \sup_{0<\xi<1} \sqrt{\frac{2}{\xi^2}\int_0^\xi d(s)\rho(s) \d s} \ \le \ c^* \ \le  \max \rho + 2 \sqrt{K_0 }.\]

\smallskip
Note that the upper bounds are similar, but not comparable, while the lower bound in \cite{DGZ} depends on the behaviour of $d\rho$ not only near 0, but in the whole interval $(0,1)$. If we compare the lower bounds in a special relevant case, taking $d(s)\equiv 1$ and $\rho(s)=s-s^2$, we get $c^*\ge 2$, while the lower bound obtained in \cite{DGZ} is $c^*\ge 1$.

\medskip
$\bullet$ \ {\em Perona-Malik operator}  \ $\Phi(s):=\dfrac{s}{1+s^2}$. 

\smallskip
 Again we have $q=1$, with $\beta=\frac12$, $\nu=1$. By applying Corollary \ref{cor:finitePDE} we obtain
\[ c^*\le \frac12 + \max f + 2K_0\] and if $K_0<\frac14$ we also have 
\[c^*\le  \max f +2\sqrt{K_0}.\]

The study of travelling fronts for this type of non-monotone operator has been carried out in \cite{CMS1} (see also \cite{CMS2}), in the particular case $d(u)\equiv 1$ and $g(u)\equiv 1$. For this specific operator the authors achieve the following upper bound for $c^*$:
\[ c^*\le \max\left\{ \sup_{0<\xi<1} \fint_0^1 f(s) \d s + 2 \sqrt{K_0}, \ \max_{0\le \xi\le 1}\{ f(s)+ 2\rho(s)\}\right\}.\]
Of course, the upper bounds are not comparable. However, note that when $K_0<\frac14$ we obtain a bound close to one of the two terms between which the authors take the maximum. 

\medskip

$\bullet$ \ {\em The general monotone case}: ($\alpha=-\infty$ and $ \beta = +\infty$)
\smallskip

In \cite{A} the existence of t.w.s. and estimate for the threshold value $c^*$  have been studied for the equation  \eqref{eq:eq1}, in the particular case $D(s)\equiv s$, but with the presence of the accumulation term, 
 where $\Psi:\R\to \R$ is a generic strictly increasing homeomorphism.

The lower bound for the constant $c^*$ 
obtained in Theorem \ref{t:main-pde} is comparable with that of Theorem 1.2 in \cite{A}. As for the upper bound for $c^*$, it coincides with \eqref{eq:stima2final} in terms of a different quantity ${\mathcal K}_0$, that is defined as
\[
	{\mathcal K}_0:= \Upsilon \sup_{\xi\in (0,1)}\fint_0^\xi \frac{\rho(s)d(s)}{s^p}\d s,
\]
provided that the quantity 
\[ 
	\Upsilon := \left( \sup \limits_{\xi \in (0,1)} \frac{|- \Phi^{-1}(-s)|}{s^p} \right) \cdot \left( \inf \limits_{\xi \in (0,1)} \frac{|- \Phi^{-1}(-s)|}{s^p} \right)^{-1} > 0.
\]
Hence, the present results, read in the particular case $\alpha=-\infty$ and $\beta=+\infty$ extend those obtained in \cite{A} to the case of non linear potential diffusion and improve the upper bound for $c^*$.


\begin{thebibliography}{99}

\bibitem{A} Anceschi F. \textit{Traveling wave solutions for reaction-diffusion-advection equations driven by a general monotone operator} J. Differ. Equ. 486 (2027) 114776.  https://doi.org/10.1016/j.jde.2026.114776

\bibitem{AC} Arias M., Campos J. \textit{
Traveling waves for a Fisher-type reaction-diffusion equation with a flux in divergence form}, Math. Mod. Meth. Appl. Sci. 33 (2023), no. 6, 1331–1372.
 https://doi.org/10.1142/S0218202523500318



		\bibitem{3} Audrito A., Vazquez J. L. \textit{Travelling wave behaviour arising in nonlinear diffusion problems posed in 
tubular domains}, J. Differ. Equ. {\bf 269: 3} (2020), 2664-2696.  https://doi.org/10.1016/j.jde.2020.02.008
		
\bibitem{S2} Bartolo R., Candela A.M., Salvatore A. \textit{On a class of superlinear $(p,q)$-
Laplacian type equations on $\mathbb{R}^N$}, J. Math. Anal. Appl. 438 (2016), 29–41. DOI: 10.1016/j.jmaa.2016.01.049

\bibitem{S3} Benci V., Fortunato D., Pisani L. \textit{Soliton like solutions of a Lorentz
invariant equation in dimension 3}, Rev. Math. Phys. 10 (1998), 315–344.  


\bibitem{BCM} Berti D., Corli A., Malaguti L. \textit{Wavefronts for degenerate diffusion-convection reaction equations with sign-changing diffusivity}, Discrete Contin. Dyn. Syst. {\bf 41:12} (2021), 6023-6046.  https://www.aimsciences.org//article/doi/10.3934/dcds.2021105 

\bibitem{BI} Born, M., Infeld, L. (1934).
Foundations of the New Field Theory.
Proceedings of the Royal Society of London. Series A, 144(852), 425–451. 
https://doi.org/10.1098/rspa.1934.0059



\bibitem{CCC} Calvo, J., Campos, J., Caselles V., Sánchez O., Soler, J.
\textit{Pattern formation in a flux limited reaction–diffusion equation of porous media type},  Inv. Math. 206 (2016), no. 1, 57-108. DOI: 10.1007/s00222-016-0649-5

\bibitem{CGSS}  Campos J., Guerrero P., S\`anchez O. ,  Soler J. \textit{On the analysis of traveling waves to
a nonlinear flux limited reaction-diffusion equation}, Ann. Inst. H. Poincar\`e C Anal. Non
Lin´eaire  30 (2013), no. 1, 141–155. DOI:
 10.1016/j.anihpc.2012.07.001


\bibitem{6} Cantarini M., Marcelli C., Papalini F. \textit{Wavefront solutions for a class of nonlinear highly degenerate 
parabolic equations}, J. Differ. Equ. 332 (2022), 278–305.  https://doi.org/10.1016/j.jde.2022.05.019

\bibitem{S5} Cherfils L., Il’yasov Y. \textit{On the stationary solutions of generalized reaction diﬀusion equations with 
$p\&q$-Laplacian}, Commun. Pure Appl. Anal. 4 (2005), 9–22. DOI: 10.3934/CPAA.2005.4.9
		
\bibitem{CMS1} Corli A., Malaguti L., Sovrano E., \textit{Wavefront solutions to reaction-convection equations with Perona-Malik diffusion}, J. Differ. Equ. 308 (2022)  474-506. https://doi.org/10.1016/j.jde.2021.09.041	
		
\bibitem{CMS2} Corli A., Malaguti L., Sovrano E. \textit{Wavefronts for Generalized Perona-Malik Equations}, Hyperbolic Problems: Theory, Numerics, Applications. Vol. I, SEMA SIMAI Springer Ser. 34, Springer, Cham, 2024.
\url{https://link.springer.com/chapter/10.1007/978-3-031-55260-1_16}


\bibitem{DGZ} Drábek P., Garrione M., Zahradníková M. \textit{Traveling Fronts for (q,r)‐Relativistic Operators: Existence and Asymptotic Properties} Mth. Nachrichten 299 (11) (2026), 3665-3688. DOI: 10.1002/mana.70261

\bibitem{12} Garrione M., Strani M., \textit{Monotone wave fronts for $p, q$-Laplacian driven reaction-diffusion equations}, 
Discrete Contin. Dyn. Syst. Ser. S {\bf 12:1} (2019), 91-103. DOI: 10.3934/dcdss.2019006

\bibitem{GS} Garrione M., Strani M. \textit{Heteroclinic traveling fronts for a generalized Fisher-Burgers equation with saturating diffusion}. Indiana Univ. Math, J. (2019), 68(6), 1767-1799. DOI: 10.1512/iumj.2019.68.7806

			
\bibitem{G11}  Garriz A. \textit{Singular integral equations with applications to traveling
		waves for doubly nonlinear diffusion}. J. Evol. Equ. 2023; {\bf 23} (54). https://doi.org/10.1007/s00028-023-00906-x
		
\bibitem{Guo} Jong-Shenq Guo J.-S.,  Shimojo M.,
\textit{Convergence to traveling waves in reaction-diffusion systems with equal diffusivities}. J. Differ. Equ. 375 (2023),
Journal of Differential Equations, 156-171. DOI: 10.1016/j.jde.2023.08.002

\bibitem{S13} He C.J., Li G.B. \textit{The regularity of weak solutions to nonlinear scalar
field elliptic equations containing $p\&q$-Laplacians}. Ann. Acad. Sci. Fenn.
Math. 33 (2008), 337–371. https://afm.journal.fi/article/view/135236/83807

\bibitem{CM} Marcelli C. \textit{Solvability of a doubly singular boundary value problem arising in front propagation for 
			reaction-diffusion equations}. Cont. Math. {\bf 6} (1) (2025), pp. 135-145. DOI:  10.37256/cm.6120256084

\bibitem{M2} Marcelli C. \textit{Finite propagation and saturation in reaction-diffusion-advection equations
governed by $p$-Laplacian operator}. J. Evol. Equ. (2026) 26:67. DOI: 10.1007/s00028-026-01213-x

\bibitem{MR} Malaguti L., Ruggerini S. \textit{Asymptotic speed of propagation for Fisher-type degenerate reaction-diffusion-convection equations}. Adv. Nonlin. Stu. {\bf 10} (2010), No. 3, 611-629. DOI: 10.1515/ans-2010-0306
		
\bibitem{13} Szarski J. \textit{Differential Inequalities}. 
			Warszawa: Instytut Matematyczny Polskiej Akademi Nauk (1965)
			


\end{thebibliography}
 \end{document}